\documentclass[11pt,reqno]{amsart}
\usepackage{amsmath,amssymb,mathtools}
\usepackage[left=1.8cm,right=1.8cm,top=2.4cm,bottom=2.4cm]{geometry}
\usepackage{microtype,xcolor,cite}
\usepackage[english]{babel}
\usepackage[colorlinks=true,urlcolor=blue,citecolor=red,linkcolor=blue,
  linktocpage,pdfpagelabels,bookmarksnumbered,bookmarksopen]{hyperref}
\usepackage[hyperpageref]{backref}
\hypersetup{
  pdftitle={Singularities of stationary solutions of the planar half-Liouville equation},
  pdfsubject={Local finiteness, homogeneous rigidity, strong compactness and sharp singular asymptotics}
}

\numberwithin{equation}{section}
\newtheorem{theorem}{Theorem}[section]
\newtheorem{proposition}[theorem]{Proposition}
\newtheorem{lemma}[theorem]{Lemma}
\newtheorem{corollary}[theorem]{Corollary}
\newtheorem{definition}[theorem]{Definition}
\newtheorem{remark}[theorem]{Remark}
\theoremstyle{remark}
\newtheorem*{remark*}{Remark}
\theoremstyle{plain}
\allowdisplaybreaks
\newcommand{\Tr}{\operatorname{Tr}}
\newcommand{\Sing}{\operatorname{Sing}}

\newif\ifrevisioncolors
\revisioncolorstrue
\DeclareRobustCommand{\YZrevisioncolour}[1]{\ifrevisioncolors\color{#1}\fi}

\title[Singularities of the planar Liouville equation involving the square root of the Laplacian]
{Singularities of stationary solutions of the planar Liouville
equation involving the square root of the Laplacian}

\author[M. Yang]{Minbo Yang}
	\address{\noindent Minbo Yang  \newline
		School of Mathematical Sciences, Zhejiang Normal University,\newline
		Jinhua 321004, Zhejiang, People's Republic of China.}\email{mbyang@zjnu.edu.cn}
	
	\author[S. Zhao]{Shunneng Zhao}
	\address{\noindent Shunneng Zhao  \newline
	School of Mathematical Sciences, Zhejiang Normal University,\newline
		Jinhua 321004, Zhejiang, People's Republic of China.}
	\email{snzhao@zjnu.edu.cn}



\begin{document}
\begin{abstract}
We prove that the singular set of a stationary weak solution to the
planar Liouville equation $(-\Delta)^{1/2}u=e^u$ in the natural local energy class is locally finite, and establish sharp
asymptotic expansions near every singular point.
To this end, we first derive uniform $L^p$ estimates for $e^u$,
$1\le p<2$, and bounds for the scaled Dirichlet energy and boundary
integral from a local energy bound, without additional Morrey assumptions.
Combining these estimates with strong compactness and the classification
of logarithmically homogeneous stationary solutions,
we obtain a uniform positive lower bound for the distance between
distinct singular points on interior disks under a common energy bound.
In addition, we show that every singular point $a$ has the same unique tangent profile
\[
U((a,0)+rX)+\log r
\longrightarrow-\log(|X|+X_3)
\quad\text{strongly in }H^1(B_R^+)
\quad\text{as }r\to0
\]
for every fixed $R>0$, where
$B_R^+=\{X\in\mathbb{R}^3:|X|<R,\ X_3>0\}$.
Consequently, the scaled boundary integral and Dirichlet energy
converge to $2\pi$ and $4\pi\log2$, respectively.
More precisely, we derive a two-term expansion beyond the limiting
profile, yielding rates $O(r^{\gamma_+})$ for the rescaled extension
and $O(r^\kappa)$ for both scaled integrals, with
$1<\gamma_+<\kappa<2$.
Finally, we establish the optimality of both rates for local stationary
solutions of the extension problem by constructing solutions whose
two asymptotic coefficients can be chosen independently.
\end{abstract}
\maketitle

\section{Introduction and main results}
In this paper we consider stationary weak solutions of the planar Liouville equation
\begin{equation}\label{eq:fractional-main}
 (-\Delta)^{1/2}u=e^u
 \qquad\text{in }\Omega,
\end{equation}
where $\Omega\subset\mathbb R^2$ is open and
$(-\Delta)^{1/2}$ denotes the half-Laplacian.
For a Schwartz function $\varphi$ on $\mathbb R^2$,
this nonlocal operator is defined by
\[
 \widehat{(-\Delta)^{1/2}\varphi}(\xi)
 =|\xi|\,\widehat{\varphi}(\xi),
 \qquad \xi\in\mathbb R^2,
\]
where $\widehat{\varphi}$ denotes the Fourier transform of $\varphi$.
Our main purpose is to determine the local structure of singularities
of stationary weak solutions in the natural local energy class.
We prove that the singular set is locally finite and that every
singular point has a unique tangent given by the same explicit
profile. We then derive a two-term asymptotic expansion and
establish the optimal convergence rates for both the rescaled
solution and its energy densities.

For the second-order Liouville equation
\begin{equation}\label{eq:local-liouville}
 -\Delta v=e^v
 \qquad\text{in }\mathcal O\subset\mathbb R^n,
\end{equation}
in the critical dimension $n=2$, classical results describe
the compactness and blow-up behavior of solutions.
For the more general equation $-\Delta v=Ve^v$,
Br\'ezis and Merle in \cite{BM} established local estimates and a blow-up
alternative under suitable bounds on the nonnegative coefficient
$V$ and the exponential integral.
Under additional assumptions on the coefficients,
Li and Shafrir in \cite{LS} further proved that the masses concentrated
at blow-up points are integer multiples of $8\pi$.
Concerning entire solutions, Farina in \cite{Farina2007} proved that
\eqref{eq:local-liouville} admits no stable classical solution
for $2\le n\le9$.
For $n\ge3$, the natural energy class admits singular solutions,
which leads to the question of partial regularity under stationarity.
In this direction, Da Lio in \cite{DaLio} proved in dimension three
that the singular set has Hausdorff dimension at most one.
This result was subsequently strengthened by Da Lio and Hyder
in \cite{DH}, who obtained
$\mathcal H^1(\operatorname{Sing}(v))=0$ without a Morrey assumption.
More recently, Fu, Wang, Wang and Wu \cite{FWWW} established
small-energy regularity for stationary weak solutions in every
dimension $n\ge3$ and proved
$\mathcal H^{n-2}(\operatorname{Sing}(v))=0$.

Related questions also arise for the biharmonic Liouville equation
$\Delta^2v=e^v$. In dimension four, Lin \cite{Lin1998}
classified the entire solutions of the conformal equation
$\Delta^2v=6e^{4v}$ with $\int_{\mathbb R^4}e^{4v}<\infty$
and $|v(x)|=o(|x|^2)$ at infinity.
Adimurthi, Robert and Struwe \cite{ARS} studied concentration
for the fourth-order equation in dimension four and exhibited
behavior that differs from the second-order theory.
Dupaigne, Ghergu, Goubet and Warnault \cite{DGGW} studied
stable and finite Morse index entire solutions, including
radial classification and the construction of nonradial
solutions. They also proved regularity and singular-set
estimates for extremal solutions of the Navier problem
on bounded domains.

\YZrevisioncolour{black}For fractional Liouville equations, the critical one-dimensional
case was studied by Da Lio, Martinazzi and Rivi\`ere \cite{DLMR}
through the relation between the half-Laplacian on the circle
and conformal immersions of the disk. Da Lio and Martinazzi
\cite{DM2017} established a compactness and blow-up alternative
on the real line under uniform bounds on the coefficient
and the exponential integral, allowing the coefficient to
change sign. For the general equation
$(-\Delta)^s u=e^u$ in $\mathbb R^n$, Duong and Nguyen
\cite{DN2022} proved nonexistence of stable entire classical
solutions when $0<s<1$ and $n<10s$.
For $n>2s$, Hyder and Yang \cite{HYclass} obtained a nonexistence theorem
for finite Morse index solutions under a sharp stability
threshold and established an extension monotonicity formula.
They also proved that stable weak solutions in domains have
singular sets of Hausdorff dimension at most $n-10s$
\cite{HYreg}. In particular, stable weak solutions are smooth
when $n=2$ and $s=\tfrac12$.
For higher orders $1<s\le2$, Fazly, Wei and Yang
\cite{FWY2025} obtained nonexistence results for finite
Morse index solutions under dimension and decay assumptions.

\YZrevisioncolour{black}For $n=2$ and $s=\tfrac12$, the explicit
singular solution in \cite{HYclass} and its harmonic extension
take the form
\YZrevisioncolour{black}\begin{equation}\label{eq:model-profile}
 u_0(x)=-\log|x|,
 \qquad
 U_0(x,t)=-\log\bigl(\sqrt{|x|^2+t^2}+t\bigr).
\end{equation}
For every $R>0$, one has $U_0\in H^1(B_R^+)$ and
$e^{u_0}\in L^1(D_R)$. Moreover, $U_0$ is stationary
across the origin, as verified in Section~\ref{i:sec:natural-energy}.
This leads us to ask whether, under stationarity alone, every
singular solution is asymptotic to \eqref{eq:model-profile} at each
singular point. We consider distributional solutions of \eqref{eq:fractional-main}
satisfying
\YZrevisioncolour{black}\begin{equation}\label{eq:natural-trace-class}
 u\in H^{1/2}_{\mathrm{loc}}(\Omega)
       \cap L_{1/2}(\mathbb R^2),
 \qquad
 e^u\in L^1_{\mathrm{loc}}(\Omega),
\end{equation}
\YZrevisioncolour{black}where
\YZrevisioncolour{black}\[
 L_{1/2}(\mathbb R^2)
 =
 \left\{
 v\in L^1_{\mathrm{loc}}(\mathbb R^2):
 \int_{\mathbb R^2}\frac{|v(x)|}{1+|x|^3}\,dx<\infty
 \right\}.
\]
\YZrevisioncolour{black}The weighted integrability ensures that
$\int_{\mathbb R^2}u(-\Delta)^{1/2}\varphi\,dx$
is finite for every $\varphi\in C_c^\infty(\Omega)$,
so the equation is well defined in the distributional sense
\cite{HYclass,HYreg}.
We associate with $u$ its canonical Poisson extension
\begin{equation}\label{eq:canonical-definition}
 U(x,t)=(P_t*u)(x),
 \qquad
 P_t(x)=\frac{1}{2\pi}
        \frac{t}{(|x|^2+t^2)^{3/2}},
 \qquad t>0.
\end{equation}
The function $U$ is harmonic in the upper half-space and has
boundary trace $u$. The extension characterization
\cite{CS} gives
\[
 -\partial_tU\big|_{t=0}=(-\Delta)^{1/2}u
 \qquad\text{in }\mathcal D'(\Omega).
\]
Moreover, \eqref{eq:natural-trace-class} implies that $U$
belongs locally to $H^1$ up to the flat boundary over $\Omega$;
see \cite[Section~1]{HYclass}.

For $a\in\Omega$ and $r>0$, let
\[
 B_r^+(a)=B_r((a,0))\cap\{t>0\},
 \qquad
 D_r(a)=B_r((a,0))\cap\{t=0\},
 \qquad
 S_r^+(a)=\partial B_r((a,0))\cap\{t>0\}
\]
denote the upper half-ball, its flat disk, and its spherical
boundary, respectively. We identify $D_r(a)$ with a disk in
$\mathbb R^2$ and suppress the center when $a=0$.
After translation and rescaling, we may work locally with
$\overline{D_2}\subset\Omega$. The Poisson extension of a
solution to \eqref{eq:fractional-main} then satisfies
\begin{equation}\label{eq:main}
 \Delta U=0\quad\text{in }B_2^+,
 \qquad
 -\partial_tU=e^u\quad\text{on }D_2,
 \qquad
 u=\operatorname{Tr}U,
\end{equation}
in the weak sense. Our local analysis also applies to
extension solutions of \eqref{eq:main} with general data
on $S_2^+$. To formulate stationarity, define the symmetric matrix
\[
 T(q)=q\otimes q-\frac12|q|^2I_3,
 \quad q\in\mathbb R^3,
 \qquad
 T(U)=T(\nabla U),
\]
where $I_3$ is the $3\times3$ identity matrix. For the extension problem \eqref{eq:main}, we use the following notion of a stationary weak solution.
\begin{definition}\label{def:stationary}
Let $U\in H^1(B_2^+)$, with trace $u=\operatorname{Tr}U$
satisfying $e^u\in L^1(D_2)$. We call $U$ a stationary weak
solution of \eqref{eq:main} if
\begin{equation}\label{eq:weak}
 \int_{B_2^+}\nabla U\cdot\nabla\varphi\,dX
 =
 \int_{D_2}e^u\varphi(x,0)\,dx
\end{equation}
\YZrevisioncolour{black}for every $\varphi\in C_c^\infty(B_2)$, and
\YZrevisioncolour{black}\begin{equation}\label{eq:stationarity}
 \int_{B_2^+}T(U):DY\,dX
 +
 \int_{D_2}e^u\operatorname{div}_xY'\,dx
 =0
\end{equation}
\YZrevisioncolour{black}for every $Y=(Y',Y_3)\in C_c^\infty(B_2;\mathbb R^3)$
such that $Y_3(x,0)=0$ on $D_2$.
Here $B_2=B_2(0)\subset\mathbb R^3$.
\end{definition}

\YZrevisioncolour{black}The vector fields in \eqref{eq:stationarity} may be nonzero
at singular points, so the identity also imposes a condition
across these points. We call a solution of
\eqref{eq:fractional-main} stationary if its canonical Poisson
extension satisfies Definition~\ref{def:stationary} locally.
We denote by $\Sing(u)$ the relatively closed set of flat
boundary points at which $U$ fails to be smooth up to the
boundary. By local Neumann regularity, this is equivalently
the set of points where $u$ has no smooth representative
in a neighborhood. Throughout the paper, $\mathcal H^\alpha$
denotes the $\alpha$-dimensional Hausdorff measure.

For a boundary point $a$ and sufficiently small $r>0$, write
\begin{equation}\label{i:eq:scaling}
 U_{a,r}(X):=U((a,0)+rX)+\log r,\qquad
 u_{a,r}(x):=u(a+rx)+\log r,
\end{equation}
and set
\[
 d_U(a,r):=\frac1r\int_{B_r^+(a)}|\nabla U|^2\,dX,
 \qquad
 p_U(a,r):=\frac1r\int_{D_r(a)}e^u\,dx.
\]
On the reference half-ball we write
\begin{equation}\label{eq:total-energy-definition}
 P(U):=\int_{D_2}e^u\,dx,
 \qquad
 E(U):=\int_{B_2^+}|\nabla U|^2\,dX+P(U).
\end{equation}
The associated monotonicity functional is
\begin{equation}\label{i:eq:mono-functional}
 \mathcal F_U(a,r)
 =\frac12d_U(a,r)-p_U(a,r)
   +\frac1{r^2}\int_{S_r^+(a)}(U+\log r)\,d\sigma .
\end{equation}
We use the continuous radial representatives of these functions.
Convergence of Radon measures, denoted by $\rightharpoonup$, is understood
against continuous compactly supported test functions, componentwise
for matrix-valued measures.

For the local equation \eqref{eq:local-liouville}, Da Lio and Hyder in
\cite{DH} established isolation of singularities and
convergence to a spherical profile in dimension three under a
Morrey bound on interior balls. More generally, Fu, Wang, Wang
and Wu in \cite{FWWW} obtained homogeneous
tangent limits and estimates for the dimension of the singular
set under analogous bounds. For the extension problem
\eqref{eq:main}, the circle classification of Da Lio, Martinazzi
and Rivi\`ere in \cite{DLMR} yields a family of
logarithmically homogeneous weak extensions. The following
theorem shows that stationarity selects a unique profile from
this family. It also derives uniform bounds for the scaled
energies from the energy on a fixed half-ball and identifies
this profile as the unique tangent at every singular point.

\begin{theorem}\label{thm:density-alternative}
\textup{(i)}
Let $U$ be a stationary weak extension solution on every
$B_R^+$, $R>0$, satisfying
\[
 U(\lambda X)=U(X)-\log\lambda
 \qquad
 \text{for every }\lambda>0
 \text{ and almost every }X\in\mathbb R^3_+.
\]
Then $U=U_0$, where $U_0$ is given by
\eqref{eq:model-profile}.

\smallskip\noindent
\textup{(ii)}
Let $U$ be a stationary weak solution of \eqref{eq:main}
with trace $u$. For every $\Lambda>0$, there exists
$C(\Lambda)<\infty$ such that $E(U)\le\Lambda$ implies
\begin{equation}\label{eq:main-interior-energy}
 \sup_{\substack{b\in D_1\\0<r<1/4}}
 \bigl(d_U(b,r)+p_U(b,r)\bigr)
 \le C(\Lambda).
\end{equation}
Under the same energy bound, for every $1\le p<2$,
\[
 \|e^u\|_{L^p(D_1)}
 \le C_{p,\Lambda}P(U),
\]
where $C_{p,\Lambda}$ depends only on $p$ and $\Lambda$.

Moreover, $\Sing(u)$ is locally finite in the flat domain.
In particular, if $\Sing(u)\ne\varnothing$, then
\[
 \dim_{\mathrm H}\Sing(u)=0.
\]
At every $a\in\Sing(u)$, the rescaled extensions satisfy
\[
 U_{a,r}\longrightarrow U_0
 \qquad\text{strongly in }H^1(B_R^+)
 \quad\text{for every fixed }R>0
\]
as $r\rightarrow0$. The convergence also holds locally in
$C^\infty(\overline{\mathbb R^3_+}\setminus\{0\})$.
Furthermore,
\[
 d_U(a,r)\longrightarrow4\pi\log2,
 \qquad
 p_U(a,r)\longrightarrow2\pi
 \qquad\text{as }r\rightarrow0,
\]
and
\[
 u(x)+\log|x-a|\longrightarrow0
 \qquad\text{as }x\rightarrow a.
\]
\end{theorem}

\begin{corollary}\label{cor:separation}
For every $\Lambda>0$, there exists $\delta(\Lambda)>0$
such that every stationary weak solution $U$ of
\eqref{eq:main} with $E(U)\le\Lambda$ satisfies
\[
 |a-b|\ge\delta(\Lambda)
 \qquad
 \text{for all distinct }a,b\in\Sing(u)\cap D_1.
\]
\end{corollary}

The main difficulty in proving
Theorem~\ref{thm:density-alternative} is to obtain
\eqref{eq:main-interior-energy} from the natural local
energy assumptions, which alone do not control
$d_U(a,r)$ uniformly in the center and scale.
 Starting from the monotonicity formula
of Hyder and Yang \cite[Theorem~1.3 and Remark~4.1]{HYclass},
in the form established in Proposition~\ref{i:prop:monotonicity},
we first rule out arbitrarily small radial dissipation about
two separated centers over the same range of scales.
Indeed, such a sequence would yield a limiting boundary
measure equal to $\pi$ times length measure on a line.
A variation transverse to this line contradicts the
stationary identity \eqref{eq:stationarity}.
This exclusion, combined with a counting argument over
scales and estimates for the Newtonian potential, gives
uniform $L^p$ bounds for the rescaled boundary exponentials
at selected radii, for every $1<p<2$.

In particular, the case $p=4/3$, by duality with the
$L^4$ trace estimate for $H^1$ functions, controls the
Dirichlet energy of the potential, while radial
differentiation controls the gradient of the harmonic
remainder. Applying these estimates at the first scale
where the normalized Dirichlet energy reaches a
sufficiently large level yields
\eqref{eq:main-interior-energy}.
Finally, strong compactness and the homogeneous
classification in Theorem~\ref{thm:density-alternative}\textup{(i)}
identify $U_0$ as the unique tangent at every singular point.

We next state the boundary regularity estimates.
We use the decomposition $U=V+H$ from
Proposition~\ref{ii:prop:p2-decomposition}, where
$V\in H^1(B_2^+)$ satisfies
\[
 \Delta V=0 \quad\text{in }B_2^+,
 \qquad
 V=0 \quad\text{on }S_2^+,
 \qquad
 -\partial_tV=e^u \quad\text{on }D_2
\]
in the weak sense. Consequently, $H$ is harmonic in
$B_2^+$ with homogeneous Neumann data on $D_2$.

\begin{theorem}
\label{thm:regularity-main}\label{ii:thm:epsilon}
There exist universal constants $\varepsilon_*,C>0$
such that every stationary weak solution $U$ of
\eqref{eq:main} with $E(U)\le\varepsilon_*$
is smooth locally up to $D_1$ and satisfies
\[
 \|e^u\|_{L^\infty(D_1)}\le CP(U),
 \qquad
 \|V\|_{L^\infty(B_{9/8}^+)}\le CP(U),
 \qquad
 \int_{B_1^+}|\nabla V|^2\,dX\le CP(U)^2.
\]
\end{theorem}

Under a fixed bound on the Dirichlet energy, regularity
also follows from smallness of the boundary integral,
with a threshold depending on that bound.
An analogous result for the
local equation was established in \cite[Theorem~6.5]{FWWW}.
\begin{theorem}\label{thm:smallboundary}
For every $\Lambda>0$, there exist constants
$\delta(\Lambda),C(\Lambda)>0$ such that every
stationary weak solution $U$ of \eqref{eq:main} with
\[
 \int_{B_2^+}|\nabla U|^2\,dX\le\Lambda,
 \qquad
 P(U)\le\delta(\Lambda)
\]
is smooth locally up to $D_1$ and satisfies
\begin{equation}\label{eq:smallboundary-estimate}
 \|e^u\|_{L^\infty(D_1)}
 \le C(\Lambda)P(U).
\end{equation}
\end{theorem}

We now turn to compactness for sequences with uniformly
bounded energy. For the local equation, the alternatives
in \cite{DH} and \cite{FWWW}
describe convergence away from a concentration set,
while strong $H^1$ convergence is established under an
additional Morrey bound in \cite{DH}
and \cite{FWWW}.
For the extension problem \eqref{eq:main}, the uniform
interior estimates in \eqref{eq:main-interior-energy}
allow us to obtain the following alternative, including
strong local $H^1$ convergence in the first case.

\begin{theorem}\label{thm:alternative}
Let $(U_j)$ be a sequence of stationary weak solutions
of \eqref{eq:main}, with traces $u_j=\Tr U_j$, satisfying
\begin{equation}\label{eq:bounded-energy}
 \sup_j E(U_j)\le\Lambda<\infty.
\end{equation}
Write $U_j=V_j+H_j$ using the decomposition introduced
above, and set $c_j=H_j(0)$.
After passing to a subsequence, exactly one of the
following alternatives holds.

\smallskip\noindent
\textup{(i)}
We have $c_j\rightarrow c\in\mathbb R$.
There exists a stationary weak solution
$U\in H^1(B_2^+)$ of \eqref{eq:main}, with trace
$u=\Tr U$, such that, for every $0<\rho<2$ and
$1\le p<2$,
\begin{equation}\label{eq:finite-strong}
 \begin{aligned}
 U_j&\rightharpoonup U
 &&\text{in }H^1(B_2^+),\\
 U_j&\longrightarrow U
 &&\text{strongly in }H^1(B_\rho^+),\\
 e^{u_j}&\longrightarrow e^u
 &&\text{strongly in }L^p(D_\rho).
 \end{aligned}
\end{equation}
Moreover, $U_j\rightarrow U$ locally smoothly in $B_2^+$
and up to $D_2\setminus\Sing(u)$.

\smallskip\noindent
\textup{(ii)}
We have $c_j\rightarrow-\infty$.
For every $0<\rho<2$,
\begin{equation}\label{eq:collapse}
 \operatorname*{ess\,sup}_{B_\rho^+}U_j
 \longrightarrow-\infty,
 \qquad
 \|e^{u_j}\|_{L^\infty(D_\rho)}
 \longrightarrow0,
 \qquad
 V_j\longrightarrow0
 \quad\text{strongly in }H^1(B_\rho^+).
\end{equation}
For every compact subset $K\subset D_2$, the solutions
$U_j$ are smooth up to the flat boundary near $K$
for all sufficiently large $j$. Furthermore,
\begin{equation}\label{eq:collapse-normalized}
 U_j-c_j\longrightarrow H
 \qquad
 \text{locally smoothly in }B_2^+
 \text{ and up to }D_2,
\end{equation}
where $H$ is harmonic in $B_2^+$ and satisfies
\[
 H(0)=0,
 \qquad
 \partial_tH=0 \quad\text{on }D_2.
\]
\end{theorem}

In alternative \textup{(i)}, the local $L^p$ bounds
with $4/3<p<2$, together with almost-everywhere
convergence of the traces, give strong $L^{4/3}$
convergence of the boundary exponentials on smaller
disks. Testing the difference of the weak equations
and using the $L^4$ trace estimate then yields strong
convergence of the gradients. This permits passage
to the stationary identity, including for test
vector fields that do not vanish on the singular set.

We next determine the first two terms beyond $U_0$ and
the optimal convergence rates. Linearization around $U_0$
in cylindrical coordinates leads to the Robin operator
$L=-\Delta_M$ on $M=\mathbb S^2_+$, with boundary condition
$\partial_\nu\phi=\phi$ on $\partial M$, where $\nu$ denotes
the outward unit conormal. Let
$\lambda_+<\lambda_{++}<\lambda_3$ be its first three
distinct positive eigenvalues, and set
\[
 g(\lambda)=\frac{\sqrt{1+4\lambda}-1}{2},
 \qquad
 (\gamma_+,\kappa,\gamma_3)
 =\bigl(g(\lambda_+),g(\lambda_{++}),g(\lambda_3)\bigr).
\]
The eigenspace $E_+=\ker(L-\lambda_+)$ consists of angular
modes of frequency two, whose traces have zero average
on $\partial M$. The eigenvalue $\lambda_{++}$ is simple,
and its eigenfunction $\chi$ is invariant under rotations
about the vertical axis. We normalize $\chi=1$ on
$\partial M$. These spectral properties, together with
$1<\gamma_+<\kappa<2$, are established in
Section~\ref{sec:spectral-asymptotics}.

\begin{theorem}\label{cor:second-mode-density-asymptotics}
Let $U$ be a stationary weak extension solution with
trace $u$, and let $a\in\Sing(u)$. There exists a unique
pair $(\psi_a,c_a)\in E_+\times\mathbb R$ such that,
writing
\[
 r=|X-(a,0)|,
 \qquad
 \omega=\frac{X-(a,0)}{r},
\]
we have, for every
$\kappa<\eta<\min\{2\gamma_+,\gamma_3\}$,
\begin{equation}\label{eq:second-angular-expansion}
 U(X)
 =U_0(X-(a,0))
  +r^{\gamma_+}\psi_a(\omega)
  +c_a r^\kappa\chi(\omega)
  +O(r^\eta)
\end{equation}
as $r\rightarrow0$. The expansion holds uniformly up to
the flat boundary, and spatial derivatives of order
$k$ of the remainder are $O(r^{\eta-k})$ for every
integer $k\ge0$.
In particular, for every fixed $R>0$,
\[
 \|U_{a,r}-U_0\|_{H^1(B_R^+)}
 +\|e^{u_{a,r}}-|x|^{-1}\|_{L^1(D_R)}
 =O_R(r^{\gamma_+}).
\]
Moreover, the scaled boundary and Dirichlet integrals
satisfy
\begin{align}
 p_U(a,r)
 &=2\pi+\frac{2\pi c_a}{\kappa+1}r^\kappa
   +O(r^\eta),
 \label{eq:sharp-boundary-density}\\
 d_U(a,r)
 &=4\pi\log2+\frac{4\pi c_a}{\kappa}r^\kappa
   +O(r^\eta).
 \label{eq:sharp-dirichlet-density}
\end{align}

Every sufficiently small pair in $E_+\times\mathbb R$
is realized as the coefficients in
\eqref{eq:second-angular-expansion} by a local stationary
weak extension on a half-ball. Consequently, the
exponents $\gamma_+$ for the rescaled profile and
$\kappa$ for the scaled integrals are optimal in this
local class.
\end{theorem}

\begin{remark}
At every singular point $a$,
$e^{u(x)}=|x-a|^{-1}(1+o(1))$ as $x\rightarrow a$.
Hence $e^u\notin L^2(D_r(a))$ for every sufficiently
small $r>0$, so the range $1\le p<2$ in
Theorem~\ref{thm:density-alternative}\textup{(ii)}
is optimal.
\end{remark}

The expansion further determines the leading term of
the circular relative entropy. Write
\[
 \langle f\rangle
 =\frac1{2\pi}\int_0^{2\pi}f(\theta)\,d\theta.
\]
For $a\in\Sing(u)$, use the smooth representative of $u$
on a punctured neighborhood of $a$ and define, for
sufficiently small $r>0$,
\begin{equation}\label{eq:circle-relative-entropy}
 h_{a,r}(\theta)
 =\frac{e^{u(a+re^{i\theta})}}
        {\langle e^{u(a+re^{i\cdot})}\rangle},
 \qquad
 \mathcal H_a(r)
 =\langle h_{a,r}\log h_{a,r}\rangle.
\end{equation}

\begin{corollary}\label{thm:angular-entropy-main}
At every singular point $a$,
\begin{equation}\label{eq:angular-entropy-asymptotic}
 \mathcal H_a(r)
 =\frac12 r^{2\gamma_+}
   \langle|\Tr\psi_a|^2\rangle
  +o(r^{2\gamma_+})
 \qquad\text{as }r\rightarrow0,
\end{equation}
where $\psi_a$ is the coefficient in
\eqref{eq:second-angular-expansion}.
In particular, if $u$ is radial about $a$ in a
punctured neighborhood of $a$, then $\psi_a=0$.
\end{corollary}

Our paper is organized as follows. In
Section~\ref{i:sec:natural-energy},
we first establish the monotonicity formula  and classify the
homogeneous stationary extensions.
We then prove uniform boundary integrability and the
interior estimate \eqref{eq:main-interior-energy} in
Section~\ref{sec:all-singularities}.
In Section~\ref{sec:boundary-regularity}, we use these estimates
to establish boundary $\varepsilon$-regularity, regularity under
a small boundary integral and strong compactness.
We then apply these results to prove local finiteness of the
singular set and identify the unique tangent profile at every
singular point.
Finally, Section~\ref{sec:spectral-asymptotics}
derives the sharp asymptotic expansions and constructs
solutions realizing their coefficients.

\YZrevisioncolour{black}\section{Monotonicity and rigidity of homogeneous solutions}\label{i:sec:natural-energy}
In this section, we first establish the monotonicity formula under the natural energy assumptions and record its behavior under rescaling. In addition, we prove the rigidity of logarithmically homogeneous stationary
solutions stated in Theorem~\ref{thm:density-alternative}\textup{(i)}.

The rescalings \eqref{i:eq:scaling} preserve both the weak equation
\eqref{eq:weak} and stationarity \eqref{eq:stationarity}. We write
\YZrevisioncolour{black}\begin{equation}\label{i:eq:scaled-energy}
 \begin{aligned}
 \mathcal E_U(a,r)
 &:=\frac1r\left(
       \int_{B_r^+(a)}|\nabla U|^2\,dX
       +\int_{D_r(a)}e^u\,dx
     \right)\\
 &=\int_{B_1^+}|\nabla U_{a,r}|^2\,dX
   +\int_{D_1}e^{u_{a,r}}\,dx
 \end{aligned}
\end{equation}
for the scaled energy.
The canonical Poisson extension is compatible with
these rescalings, since
\[
 (P_t*u_{a,r})(x)=U(a+rx,rt)+\log r.
\]

We next consider the monotonicity formula of Hyder and Yang
\cite[Theorem~1.3 and Remark~4.1]{HYclass}.
Their result assumes additional trace regularity.
For a measurable set $E$, $\mathbf1_E$ denotes its
characteristic function, equal to one on $E$ and zero
outside $E$.
\begin{proposition}\label{i:prop:monotonicity}
Let $U\in H^1(B_R^+)$ be a stationary weak solution with
trace $u$ and $e^u\in L^1(D_R)$.
The functional $\mathcal F_U(r)=\mathcal F_U(0,r)$
defined in \eqref{i:eq:mono-functional} has a locally
absolutely continuous representative on $(0,R)$, and
\YZrevisioncolour{black}\begin{equation}\label{i:eq:mono-derivative}
 \mathcal F_U'(r)
 =\frac1r\int_{S_r^+}
   \left(\partial_rU+\frac1r\right)^2\,d\sigma
\end{equation}
\YZrevisioncolour{black}for almost every $r\in(0,R)$, where
$\partial_rU=\nabla U\cdot X/|X|$.
Consequently, for $0<a<b<R$,
\YZrevisioncolour{black}\begin{equation}\label{i:eq:mono-integrated}
 \mathcal F_U(b)-\mathcal F_U(a)
 =\int_{B_b^+\setminus B_a^+}
   \frac1{|X|}
   \left(\partial_rU+\frac1{|X|}\right)^2\,dX.
\end{equation}
\YZrevisioncolour{black}In particular, $\mathcal F_U$ is nondecreasing.
\end{proposition}

\YZrevisioncolour{black}\begin{proof}
\YZrevisioncolour{black}Set
\YZrevisioncolour{black}\[
 D(r)=\int_{B_r^+}|\nabla U|^2\,dX,
 \qquad
 P(r)=\int_{D_r}e^u\,dx.
\]
\YZrevisioncolour{black}By coarea, $D,P\in W^{1,1}(0,R)$.
Testing \eqref{eq:weak} with radial cutoffs that equal
one near the origin and approximate
$\mathbf 1_{B_r}$ gives
\YZrevisioncolour{black}\[
 \int_{S_r^+}\partial_rU\,d\sigma=-P(r)
\]
\YZrevisioncolour{black}for almost every $r$.
Similarly, applying \eqref{eq:stationarity} to
$Y(X)=X\eta(|X|)$ and approximating radial cutoffs yields
\YZrevisioncolour{black}\[
 \frac r2D'(r)-\frac12D(r)-rP'(r)+2P(r)
 =r\int_{S_r^+}|\partial_rU|^2\,d\sigma
\]
\YZrevisioncolour{black}for almost every $r$.

\YZrevisioncolour{black}Let
\YZrevisioncolour{black}\[
 m(r)=\int_{\mathbb S^2_+}U(r\omega)\,d\sigma_\omega.
\]
\YZrevisioncolour{black}Sobolev slicing gives $m\in H^1_{\mathrm{loc}}(0,R)$ and
\YZrevisioncolour{black}\[
 m'(r)
 =\frac1{r^2}\int_{S_r^+}\partial_rU\,d\sigma
 =-\frac{P(r)}{r^2}.
\]
\YZrevisioncolour{black}Hence
\YZrevisioncolour{black}\[
 \mathcal F_U(r)
 =\frac{D(r)}{2r}-\frac{P(r)}r+m(r)+2\pi\log r
\]
\YZrevisioncolour{black}is locally absolutely continuous.
Differentiating and using the preceding identities proves
\eqref{i:eq:mono-derivative}.
Integration and coarea give \eqref{i:eq:mono-integrated}.
\end{proof}

\YZrevisioncolour{black}For the rescaling $U_{0,\rho}$ in \eqref{i:eq:scaling},
the definition of the functional gives
\YZrevisioncolour{black}\[
 \mathcal F_{U_{0,\rho}}(r)=\mathcal F_U(\rho r),
 \qquad 0<r<R/\rho.
\]
\YZrevisioncolour{black}Moreover, if $\mathcal F_U$ is constant on an interval
$I\subseteq(0,R)$, then \eqref{i:eq:mono-integrated}
and Sobolev slicing imply
\YZrevisioncolour{black}\[
 U(r\omega)=-\log r+\Phi(\omega)
 \quad\text{for almost every }(r,\omega)
 \in I\times\mathbb S^2_+,
\]
\YZrevisioncolour{black}for some $\Phi\in H^1(\mathbb S^2_+)$.

Next, we prove the rigidity of logarithmically homogeneous stationary
solutions stated in Theorem~\ref{thm:density-alternative}\textup{(i)}.

\YZrevisioncolour{black}\begin{proposition}\label{i:prop:homogeneous-classification}
\YZrevisioncolour{black}Let $U\in H^1_{\mathrm{loc}}(\overline{\mathbb R^3_+})$
satisfy \eqref{eq:weak} in the half-space, with trace
$u$ and $e^u\in L^1_{\mathrm{loc}}(\mathbb R^2)$.
Suppose that, for every $\rho>0$,
\YZrevisioncolour{black}\begin{equation}\label{i:eq:log-homogeneity}
 U(\rho X)=U(X)-\log\rho
 \quad\text{for almost every }X\in\mathbb R^3_+.
\end{equation}
\YZrevisioncolour{black}Then $U=U_b$ for some $b\in\mathbb R^2$ with $|b|<1$,
where
\YZrevisioncolour{black}\begin{equation}\label{i:eq:Ub-family}
 U_b(x,t)
 =\log\lambda
  -\log\bigl(\sqrt{|x|^2+t^2}+\lambda t-b\cdot x\bigr),
 \qquad
 \lambda=\sqrt{1-|b|^2}.
\end{equation}
\YZrevisioncolour{black}Its trace is
\YZrevisioncolour{black}\begin{equation}\label{i:eq:ub-trace}
 u_b(x)=\log\lambda-\log\bigl(|x|-b\cdot x\bigr).
\end{equation}
\YZrevisioncolour{black}Conversely, every $U_b$ with $|b|<1$ has these properties.
\end{proposition}

\YZrevisioncolour{black}\begin{proof}
\YZrevisioncolour{black}Homogeneity and Sobolev slicing give
\YZrevisioncolour{black}\[
 U(r\omega)=-\log r+\Phi(\omega),
 \qquad
 \Phi\in H^1(\mathbb S^2_+).
\]
\YZrevisioncolour{black}Its trace $\psi$ belongs to $H^{1/2}(\mathbb S^1)$,
and integration over a planar annulus gives
$e^\psi\in L^1(\mathbb S^1)$.
Testing \eqref{eq:weak} with products of radial and
angular functions yields
\YZrevisioncolour{black}\[
 \int_{\mathbb S^2_+}
 \nabla_{\mathbb S^2}\Phi\cdot\nabla_{\mathbb S^2}\chi\,d\sigma
 =
 \int_{\mathbb S^1}e^\psi\chi\,d\theta
 -\int_{\mathbb S^2_+}\chi\,d\sigma
\]
\YZrevisioncolour{black}for every smooth $\chi$ on the closed hemisphere.

\YZrevisioncolour{black}Set $\Phi_0(\omega)=-\log(1+\omega_3)$.
Then $W=\Phi-\Phi_0$ is harmonic on the hemisphere,
with trace $\psi$ and outward normal derivative
$e^\psi-1$.
Under the stereographic projection
\YZrevisioncolour{black}\begin{equation}\label{i:eq:stereographic-hemisphere}
 z=\frac{\omega_1+i\omega_2}{1+\omega_3},
\end{equation}
\YZrevisioncolour{black}$W$ corresponds to a harmonic function $w$ on the unit
disk. Conformal invariance and the unit boundary
conformal factor give
\YZrevisioncolour{black}\begin{equation}\label{i:eq:circle-constant-curvature}
 |D|\psi=e^\psi-1
 \qquad\text{in }\mathcal D'(\mathbb S^1),
\end{equation}
\YZrevisioncolour{black}where $|D|$ is the Dirichlet-to-Neumann operator
of the unit disk.
By \cite[Corollary~2.3]{DLMR}, there exists
$a\in\mathbb C$, $|a|<1$, such that
\YZrevisioncolour{black}\[
 \psi(e^{i\theta})
 =\log\frac{1-|a|^2}{|e^{i\theta}-a|^2}.
\]
\YZrevisioncolour{black}The unique harmonic $H^1$ extension of this trace is
\YZrevisioncolour{black}\[
 w(z)=\log(1-|a|^2)-2\log|1-\overline a z|.
\]
\YZrevisioncolour{black}Returning to the hemisphere gives \eqref{i:eq:Ub-family}
with
\YZrevisioncolour{black}\[
 b=\frac{2(\Re a,\Im a)}{1+|a|^2},
 \qquad
 \lambda=\frac{1-|a|^2}{1+|a|^2}.
\]

\YZrevisioncolour{black}Conversely, reversing this construction shows that
$U_b$ satisfies the weak equation away from the origin.
The explicit formula gives
\YZrevisioncolour{black}\[
 |U_b(X)+\log|X||\le C_b,
 \qquad
 |\nabla U_b(X)|\le\frac{C_b}{|X|},
 \qquad
 e^{u_b(x)}\le\frac{C_b}{|x|}.
\]
\YZrevisioncolour{black}Thus $U_b$ belongs to the required local energy class.
A cutoff around the origin produces an error
$O(\varepsilon)$, so the weak equation also holds
across the origin.
\end{proof}

\YZrevisioncolour{black}We now determine which members of the family
\eqref{i:eq:Ub-family} are stationary across the origin.
For a test vector field $Y$ as in
Definition~\ref{def:stationary}, let $\mathcal S_U(Y)$
denote the left-hand side of \eqref{eq:stationarity}.

\YZrevisioncolour{black}\begin{proposition}\label{i:prop:stationary-family}
\YZrevisioncolour{black}For every $U_b$ in \eqref{i:eq:Ub-family}
and every such $Y$,
\YZrevisioncolour{black}\begin{equation}\label{i:eq:stationary-defect}
 \mathcal S_{U_b}(Y)
 =2\pi\left(
       \log\frac{1+\lambda}{\lambda}
       -\frac1{1+\lambda}
      \right)b\cdot Y'(0).
\end{equation}
\YZrevisioncolour{black}Moreover, for every $r>0$,
\YZrevisioncolour{black}\begin{equation}\label{i:eq:homogeneous-energy-values}
 \int_{D_r}e^{u_b}\,dx=2\pi r,
 \qquad
 \int_{B_r^+}|\nabla U_b|^2\,dX
 =4\pi r\log\frac{1+\lambda}{\lambda}.
\end{equation}
\end{proposition}

\YZrevisioncolour{black}\begin{proof}
\YZrevisioncolour{black}Set $q=(-b,\lambda)$ and write $X=R\omega$.
The explicit formula for $U_b$ gives
\YZrevisioncolour{black}\[
 T(U_b)\omega
 =\frac{q}{R^2(1+q\cdot\omega)},
 \qquad
 |\nabla U_b|^2
 =\frac{2}{R^2(1+q\cdot\omega)}.
\]
\YZrevisioncolour{black}Away from the origin, $\operatorname{div}T(U_b)=0$
and the tangential component of $T(U_b)(-e_3)$
equals $\nabla_x(e^{u_b})$.
Integration by parts outside $B_\varepsilon^+$ gives
\YZrevisioncolour{black}\[
 \mathcal S_{U_b}(Y)
 =-\lim_{\varepsilon\rightarrow0}
 \left(
  \int_{S_\varepsilon^+}
       T(U_b)\omega\cdot Y\,d\sigma
  +\int_{\partial D_\varepsilon}
       e^{u_b}\vartheta\cdot Y'\,d\sigma
 \right),
\]
\YZrevisioncolour{black}where $\vartheta=x/|x|$.
The integrals of $|T(U_b)\omega|$ over $S_\varepsilon^+$
and $e^{u_b}$ over $\partial D_\varepsilon$ are uniformly bounded,
so replacing $Y$ by $Y(0)$ introduces an
$O(\varepsilon)$ error. Since $Y_3(0)=0$, this yields
\YZrevisioncolour{black}\[
 \mathcal S_{U_b}(Y)=(bI_b-J_b)\cdot Y'(0),
\]
\YZrevisioncolour{black}where
\YZrevisioncolour{black}\[
 I_b=\int_{\mathbb S^2_+}
       \frac{d\sigma}{1+q\cdot\omega},
 \qquad
 J_b=\int_{\mathbb S^1}
       \frac{\lambda\vartheta}{1-b\cdot\vartheta}\,d\sigma.
\]
\YZrevisioncolour{black}Integration in spherical and circular coordinates gives
\YZrevisioncolour{black}\[
 I_b
 =2\pi\int_0^1\frac{dz}{z+\lambda}
 =2\pi\log\frac{1+\lambda}{\lambda},
 \qquad
 J_b=\frac{2\pi b}{1+\lambda}.
\]
\YZrevisioncolour{black}This proves \eqref{i:eq:stationary-defect}.

\YZrevisioncolour{black}Integrating \eqref{i:eq:circle-constant-curvature}
over $\mathbb S^1$ gives $\int_{\mathbb S^1}e^\psi=2\pi$,
which yields the boundary identity in
\eqref{i:eq:homogeneous-energy-values}.
The Dirichlet energy identity follows by polar
integration:
\YZrevisioncolour{black}\[
 \int_{B_r^+}|\nabla U_b|^2\,dX=2rI_b.
\]
\end{proof}

\YZrevisioncolour{black}The preceding identity singles out the stationary member
of the homogeneous family.
\YZrevisioncolour{black}\begin{proof}[Proof of
Theorem~\ref{thm:density-alternative}\textup{(i)}]
\YZrevisioncolour{black}By Proposition~\ref{i:prop:homogeneous-classification},
$U=U_b$ for some $|b|<1$.
The coefficient of $b\cdot Y'(0)$ in
\eqref{i:eq:stationary-defect} is strictly positive,
since $\log(1+s)>s/(1+s)$ for $s>0$.
As $Y'(0)$ can be any vector in $\mathbb R^2$,
stationarity forces $b=0$, and hence $U=U_0$.
Conversely, \eqref{i:eq:stationary-defect} with $b=0$
verifies stationarity of $U_0$ across the origin.
\end{proof}

\YZrevisioncolour{black}Finally, $U_0$ is the canonical Poisson extension of
$u_0=-\log|x|$:
\YZrevisioncolour{black}\begin{equation}\label{i:eq:canonical-model}
 (P_t*u_0)(x)=U_0(x,t).
\end{equation}
\YZrevisioncolour{black}Indeed, $u_0$ belongs to the natural trace class.
By the extension and scaling properties in
Section~\ref{i:sec:natural-energy}, the difference
$P_t*u_0-U_0$ is harmonic, locally $H^1$ up to the
flat boundary, homogeneous of degree zero, and has
zero trace. Its angular part is therefore a weakly
harmonic function in $H^1_0(\mathbb S^2_+)$ and
must vanish. This proves \eqref{i:eq:canonical-model}.

\section{Uniform boundary integrability and interior energy bounds}
\label{sec:all-singularities}

We prove \eqref{eq:main-interior-energy} uniformly in
the center and radius. Starting from the radial identities
below, we control the number of centers with small radial
dissipation over a range of scales. This gives integral
estimates for $e^u$, which we then use to bound the
Dirichlet energy.

\begin{lemma}\label{prop:mean-radial-estimate}
Let $U$ be a stationary weak extension solution on
$B_{R_0}^+(a)$, with trace $u$. For $s>0$, put
$r=R_0e^{-s}$ and write
\[
 d(s)=d_U(a,r),
 \qquad
 p(s)=p_U(a,r),
 \qquad
 F(s)=\mathcal F_U(a,r).
\]
Let $M=\mathbb S^2_+$ and define
\[
 \Phi(s,\omega)=U((a,0)+r\omega)+\log r,
 \qquad
 m(s)=\int_M\Phi(s,\omega)\,d\sigma,
\]
\[
 q(s)=\int_M|\partial_s\Phi(s,\omega)|^2\,d\sigma,
 \qquad
 B(s)=\int_{\partial D_r(a)}e^u\,d\mathcal H^1.
\]
Then $d,p,m,F$ have locally absolutely continuous
representatives on $(0,\infty)$ and satisfy, for almost
every $s>0$,
\begin{align}
 F'&=-q,
 \qquad m'=p-2\pi,
 \qquad p'=p-B,
 \qquad |p-2\pi|^2\le2\pi q,
 \label{eq:gain-radial}\\
 d'&=4\pi-2B-2q.
 \label{eq:radial-energy-slope}
\end{align}
For these representatives,
\begin{equation}\label{eq:mean-upper-unconditional}
 m(s)\le F(s)+2\pi
 \qquad\text{for every }s>0.
\end{equation}
\end{lemma}

\begin{proof}
Sobolev slicing, coarea, and the radial identities in
the proof of Proposition~\ref{i:prop:monotonicity}
give local absolute continuity and
\[
 F'=-q,
 \qquad
 m'=p-2\pi,
 \qquad
 p'=p-B.
\]
Since $|M|=2\pi$, Cauchy--Schwarz yields
$|m'|^2\le2\pi q$, proving \eqref{eq:gain-radial}.
Differentiating
\[
 F=\frac12d-p+m
\]
then gives \eqref{eq:radial-energy-slope}.
Since $B,q\ge0$, we have $d'\le4\pi$, and hence
$d(s)=O(1+s)$ as $s\rightarrow\infty$.
Testing \eqref{eq:weak} with a nonnegative cutoff
supported in $B_{2r}((a,0))$, equal to one on
$B_r((a,0))$, and with gradient bounded by $C/r$,
we obtain by Cauchy--Schwarz
\begin{equation}\label{eq:log-cutoff-bound}
 p_U(a,r)\le C\sqrt{d_U(a,2r)}
 \qquad(0<2r<R_0).
\end{equation}
Consequently, for sufficiently large $s$,
\[
 p(s)\le C\sqrt{d(s-\log2)}
       =O(\sqrt{1+s}).
\]

Finally, set
\[
 h=m-F-2\pi=p-\frac12d-2\pi.
\]
The preceding bounds imply $e^{-s}h(s)\rightarrow0$
as $s\rightarrow\infty$, while
\[
 \frac{d}{ds}\bigl(e^{-s}h(s)\bigr)
 =e^{-s}\left(\frac12d(s)+q(s)\right)\ge0
\]
for almost every $s>0$.
Thus $e^{-s}h(s)\le0$ for every $s>0$, which proves
\eqref{eq:mean-upper-unconditional}.
\end{proof}

In what follows, we take $R_0=1$ and write
$F_a(s)=\mathcal F_U(a,e^{-s})$, with $q_a(s)$ denoting
the corresponding radial dissipation.
Let $U^{\mathrm e}(x,t)=U(x,|t|)$ be the even reflection
of $U$. The weak equation \eqref{eq:weak} gives
\[
 -\Delta U^{\mathrm e}
 =2e^u\,\mathcal H^2\lfloor\{t=0\}
\]
in the reflected domain. If $Y=(Y',Y_3)$ is a smooth
vector field compactly supported in this domain, with
$Y'$ even and $Y_3$ odd in $t$, then
\eqref{eq:stationarity} yields
\begin{equation}\label{eq:full-reflected-stationarity}
 \int T(U^{\mathrm e}):DY\,dX
 +2\int_{\{t=0\}}e^u\operatorname{div}_xY'\,dx=0.
\end{equation}

The next lemma prevents the radial dissipation from
being simultaneously small at two separated centers.

\begin{lemma}\label{lem:gain-pair}
For every integer $h\ge1$, there exist integers
$n,k_0\ge1$, with $k_0\log2>n$, such that the following
holds. Let $U$ be a stationary weak extension solution
on $B_{16}^+$. If $k\ge k_0$ and $a,b\in D_8$ satisfy
\[
 2^{-k-h}\le |a-b|\le\sqrt2\,2^{-k},
\]
then
\begin{equation}\label{eq:gain-window}
 \max_{c\in\{a,b\}}
 \int_{k\log2-n}^{k\log2+n}q_c(s)\,ds>\frac1n.
\end{equation}
\end{lemma}

\begin{proof}
Assume, for contradiction, that this bound fails. We may choose $n_j\rightarrow\infty$,
$k_j\log2-n_j\rightarrow\infty$, solutions $U_j$, and
centers $a_j,b_j$ satisfying the stated separation,
such that both integrals in \eqref{eq:gain-window}
are at most $1/n_j$.

Set $r_j=|b_j-a_j|$. Rescale about $a_j$ by $r_j$,
including the additive term $\log r_j$, and rotate
the horizontal coordinates so that $b_j$ becomes
$e_1$. Let $V_j$ be the even reflection of the resulting
extension and set
$f_j=\exp(V_j|_{\{t=0\}})$.
Since $|-\log r_j-k_j\log2|$ is bounded in terms of $h$,
the vanishing dissipation gives, for $c=0,e_1$ and
every $0<\ell<L<\infty$,
\begin{equation}\label{eq:gain-def}
 \int_{\ell<|X-c|<L}
 |(X-c)\cdot\nabla V_j+1|^2\,dX\longrightarrow0.
\end{equation}
Indeed, the corresponding integral with weight
$|X-c|^{-3}$ equals twice the radial dissipation over
the associated logarithmic interval.
For $c=0,e_1$, define the rescaled disk ratios
\[
 p_{j,c}(s)
 =e^s\int_{D_{e^{-s}}(c)}f_j\,dx.
\]
By \eqref{eq:gain-radial},
$p_{j,c}\rightarrow2\pi$ in $L^2_{\mathrm{loc}}(\mathbb R)$.
This convergence is locally uniform. To see this,
$p_{j,c}'\le p_{j,c}$ gives, for every $b>0$,
\[
 \frac{1}{e^b-1}\int_s^{s+b}p_{j,c}(t)\,dt
 \le p_{j,c}(s)
 \le
 \frac{1}{1-e^{-b}}\int_{s-b}^{s}p_{j,c}(t)\,dt.
\]
Passing to the limit and then letting $b\rightarrow0$
proves the assertion.
Consequently, the measures $\mu_j=f_j\,dx$ have uniformly
bounded mass on compact subsets of the plane.
After extraction, $\mu_j\rightharpoonup\mu$ locally
as Radon measures, and
\[
 \mu(D_R(c))=2\pi R
 \qquad(c=0,e_1,\ R>0).
\]
The identity follows first at continuity radii and
then at every radius by approximation. In particular,
$\mu(\{0\})=\mu(\{e_1\})=0$.
Regard these measures as measures on $\mathbb R^3$
supported in $\{t=0\}$, and set
\[
 E_{j,c}=(X-c)\cdot\nabla V_j+1.
\]
Since $-\Delta V_j=2\mu_j$,
\[
 \Delta E_{j,c}
 =-2\bigl((X-c)\cdot\nabla+2\bigr)\mu_j.
\]
Using \eqref{eq:gain-def}, we obtain
\[
 \int (X-c)\cdot\nabla\varphi\,d\mu
 =-\int\varphi\,d\mu
\]
for tests supported away from $c$.
A cutoff around $c$ extends this identity to all
compactly supported smooth tests: the cutoff error
is bounded by $C\mu(B_{2\varepsilon}(c))$, which tends
to zero. Subtracting the identities for $c=0$ and
$c=e_1$ gives $\partial_1\mu=0$.
Thus, in planar coordinates $(x_1,y)$,
\[
 \mu=dx_1\otimes\sigma(dy)
\]
for a locally finite positive measure $\sigma$.
The disk identity becomes
\[
 \int_{|y|<R}
 \sqrt{1-\frac{y^2}{R^2}}\,d\sigma(y)=\pi
 \qquad(R>0).
\]
Letting $R\rightarrow0$ gives $\sigma(\{0\})=\pi$.
Positivity and the same identity for arbitrary $R$
then imply $\sigma=\pi\delta_0$. Hence
\begin{equation}\label{eq:gain-line}
 \mu=\pi\mathcal H^1\big|_{\mathbb R e_1}.
\end{equation}

We now use \eqref{eq:full-reflected-stationarity}.
Write
\[
 X=(x_1,y,z),
 \qquad W=(0,y,z),
 \qquad R=(y^2+z^2)^{1/2}.
\]
Choose $0\le\phi\in C_c^\infty((1/4,3/4))$ with
$\int\phi=1$, and a smooth nonnegative cutoff $\chi$
such that $\chi=1$ near zero, $\chi=0$ for $R\ge1/8$,
and $\chi'\le0$. Set
\[
 Y(X)=\phi(x_1)\chi(R)W.
\]
On its support, subtracting the two expressions in
\eqref{eq:gain-def} gives
\[
 \partial_1V_j\longrightarrow0,
 \qquad
 W\cdot\nabla V_j\longrightarrow-1
 \quad\text{strongly in }L^2.
\]
A direct calculation yields
\[
 \begin{aligned}
 T(V_j):DY={}&-\phi\chi|\partial_1V_j|^2
 +\phi'\chi\,\partial_1V_j(W\cdot\nabla V_j)\\
 &+\phi R\chi'
 \left((\partial_RV_j)^2-\frac12|\nabla V_j|^2\right).
 \end{aligned}
\]
The first two terms tend to zero in $L^1$.
Since $\phi R\chi'\le0$, the last term is bounded
below by
\[
 \frac12\phi R\chi'(\partial_RV_j)^2.
\]
On the support of $\chi'$, the variable $R$ is bounded
away from zero, so
\[
 \partial_RV_j
 =R^{-1}W\cdot\nabla V_j
 \longrightarrow-\frac1R
 \quad\text{strongly in }L^2.
\]
Polar integration in $(y,z)$ therefore gives
\[
 \liminf_{j\rightarrow\infty}
 \int T(V_j):DY\,dX
 \ge
 \pi\int_0^\infty\chi'(R)\,dR=-\pi.
\]
On the line $\mathbb R e_1$,
$\operatorname{div}_xY'=\phi$.
Thus \eqref{eq:gain-line} implies
\[
 2\int_{\{z=0\}}f_j\operatorname{div}_xY'\,dx
 \longrightarrow2\pi.
\]
The left-hand side of
\eqref{eq:full-reflected-stationarity} consequently
has limit inferior at least $\pi$, a contradiction.
\end{proof}

We use this exclusion to count the centers at which
$F_a$ remains above a prescribed level.

\begin{lemma}\label{lem:gain-count}
For every $0<\sigma<1$, there exists
$\varepsilon=\varepsilon(\sigma)>0$ with the following
property. Let $U$ be a stationary weak extension solution
on $B_{16}^+$, and suppose that
\[
 \sup_{a\in D_8}\bigl(F_a(0)-L\bigr)\le C_0
\]
for some $L\in\mathbb R$.
For every $T=k\log2\ge T_0(C_0,\sigma)$, the set
\[
 E_T=\{a\in D_7:F_a(T)-L\ge-\varepsilon T\}
\]
meets at most $Ce^{\sigma T}$ dyadic squares of side
$e^{-T}$, where $C$ depends only on $C_0$ and $\sigma$.
All dyadic squares are taken half-open.
\end{lemma}

\begin{proof}
Choose an integer $h\ge1$ such that
\[
 \frac{\log9}{h\log2}<\frac{\sigma}{4},
\]
and take $n,k_0$ from Lemma~\ref{lem:gain-pair}.
Call a point $a$ good at generation $m\ge k_0$ if
\[
 \int_{m\log2-n}^{m\log2+n}q_a(s)\,ds\le\frac1n.
\]
By Lemma~\ref{lem:gain-pair}, the good points in any
dyadic square of side $2^{-m}$ have diameter at most
$2^{-m-h}$. They therefore meet at most nine descendants
of side $2^{-m-h}$. Without the good condition, there
are $2^{2h}$ possible descendants.
For $a\in E_T$, \eqref{eq:gain-radial} gives
\[
 \int_0^Tq_a(s)\,ds
 =F_a(0)-F_a(T)
 \le C_0+\varepsilon T.
\]
Choose a fixed generation $m_0\ge k_0$ with
$m_0\log2\ge n$, and divide the subsequent generations
into blocks of length $h$. Retain the blocks whose
entire range and initial dissipation window lie
in $[0,T]$. Their number is
\[
 N=\frac{T}{h\log2}+O_\sigma(1).
\]
The omitted initial and final generations contribute
only a fixed factor to the number of squares.
The dissipation windows have bounded overlap.
Since each bad block contributes more than $1/n$,
every $a\in E_T$ has at most
\[
 C_\sigma(C_0+\varepsilon T)
\]
bad blocks. Choose $0<\tau<1/2$ so that
\[
 \frac{\log9+H(\tau)}{h\log2}+2\tau<\sigma,
 \qquad
 H(\tau)=-\tau\log\tau-(1-\tau)\log(1-\tau).
\]
Taking $\varepsilon=\varepsilon(\sigma)$ sufficiently
small and then $T_0(C_0,\sigma)$ sufficiently large,
we ensure that every point of $E_T$ has at most
$\tau N$ bad blocks.

Partition $E_T$ according to the set of its bad block
indices. For a fixed set $I\subset\{1,\ldots,N\}$,
the corresponding points occupy at most nine
descendants at each good block and at most $2^{2h}$
descendants at each bad block. Their terminal squares
therefore number at most
\[
 C_\sigma\,9^{N-|I|}2^{2h|I|}.
\]
Summing over all $|I|\le\tau N$ gives
\[
 \begin{aligned}
 \#\{Q:Q\cap E_T\ne\varnothing,\ \ell(Q)=e^{-T}\}
 &\le
 C_\sigma\sum_{i=0}^{\lfloor\tau N\rfloor}
 \binom Ni\,9^{N-i}2^{2hi}\\
 &\le
 C_\sigma(N+1)
 \exp\!\left(
 N[\log9+H(\tau)+2h\tau\log2]
 \right)\\
 &\le Ce^{\sigma T}.
 \end{aligned}
\]
Here the fixed factor also accounts for refinement
through the omitted terminal generations.
The last inequality follows from the strict choice
of $\tau$ and the expression for $N$.
\end{proof}

We now convert the preceding estimate for the number
of centers into uniform integrability of the boundary
exponential. For compactly supported
$g\in L^1(\mathbb R^2)$, define
\[
 N[g](X)=\frac1{2\pi}\int_{\mathbb R^2}
 \frac{g(y)}{|X-(y,0)|}\,dy.
\]

\begin{proposition}\label{prop:gain-local}
Let $(U_j)$ be stationary weak extension solutions
on $B_{16}^+$, with traces $u_j$, and put $f_j=e^{u_j}$.
Suppose that there are numbers $0<A_j\le C$ such that,
uniformly in $j$,
\begin{equation}\label{eq:gain-family}
 \int_{D_{16}}f_j\,dx\le CA_j,
 \qquad
 \sup_{a\in D_8}
 \bigl(\mathcal F_{U_j}(a,1)-2\pi\log A_j\bigr)\le C.
\end{equation}
Then
\[
 \sup_j\|f_j/A_j\|_{L^p(D_4)}<\infty
 \qquad\text{for every }1\le p<2.
\]
\end{proposition}

\begin{proof}
The case $p=1$ follows directly from
\eqref{eq:gain-family}. Fix $1<p<2$, choose
$0<\sigma<2-p$, and suppress the index $j$.
Set
\[
 v=\frac fA,
 \qquad
 \widetilde F_x(s)=F_x(s)-2\pi\log A.
\]
By Lemma~\ref{lem:gain-count}, after decreasing
$\varepsilon$ if necessary, there is
$0<\varepsilon<2\pi$ such that
\begin{equation}\label{eq:gain-area}
 \bigl|\{x\in D_7:
 \widetilde F_x(T)\ge-\varepsilon T\}\bigr|
 \le Ce^{-(2-\sigma)T}
\end{equation}
for every sufficiently large $T=k\log2$.
The constants and the initial scale are uniform
by \eqref{eq:gain-family}.

Suppose that $4\le R<R'\le7$ and
\[
 \int_{D_{R'}}v^b\,dx\le C_b
 \qquad\text{for some }b\ge1.
\]
Extend $g=v\mathbf1_{D_{R'}}$ by zero to $\mathbb R^2$,
and let $\mathcal M$ be the centered Hardy--Littlewood
maximal operator. Choose
\[
 0<t_0<\frac12\min\{1,R'-R\},
 \qquad
 t(x)=\frac{t_0}{1+\mathcal Mg(x)},
 \qquad
 s(x)=-\log t(x).
\]
We first prove the pointwise estimate
\begin{equation}\label{eq:gain-height}
 \log v(x)
 \le s(x)+\frac{\widetilde F_x(s(x))}{2\pi}+C
 \qquad\text{for almost every }x\in D_R.
\end{equation}
Choose $0\le\xi\le1$ in $C_c^\infty(D_{16})$, with
$\xi=1$ on $D_{12}$, and write
\[
 U^{\mathrm e}=N[\xi f]+H.
\]
The reflected weak equation shows that $H$ is harmonic
in $B_{12}$. Moreover, $H$ is even in the vertical
variable. Since $N[\xi f]=U^{\mathrm e}-H$ locally,
the monotone vertical limit of the Newton potential
agrees almost everywhere with its Sobolev trace.
For $x\in D_R$ and $0<t<R'-R$, put
\[
 \overline U_t(x)
 =\frac1{2\pi}\int_{\mathbb S^2_+}
 U((x,0)+t\omega)\,d\sigma_\omega.
\]
Evenness, the mean-value property of $H$, and the
spherical average formula for the Newton kernel give
\[
 \overline U_t(x)
 =H(x,0)+\frac1{2\pi}\int_{\mathbb R^2}
 \frac{\xi(y)f(y)}{\max\{t,|x-y|\}}\,dy.
\]
Thus, for almost every $x$, using
$D_t(x)\subset D_{R'}\subset D_{12}$ and Tonelli's theorem,
\[
 \begin{aligned}
 u(x)-\overline U_t(x)
 &=\frac1{2\pi}\int_{D_t(x)}
 \left(\frac1{|x-y|}-\frac1t\right)f(y)\,dy\\
 &=\frac1{2\pi}\int_0^t\frac1{\rho^2}
       \int_{D_\rho(x)}f(y)\,dy\,d\rho\\
 &\le\frac A2\,t\,\mathcal Mg(x).
 \end{aligned}
\]
At $t=t(x)$, the last expression is uniformly bounded.
On the other hand, with $s=-\log t$,
\[
 \overline U_t(x)
 =s+\frac{m_x(s)}{2\pi}
 \le s+\frac{F_x(s)}{2\pi}+1
\]
by \eqref{eq:mean-upper-unconditional}.
These identities hold for the continuous radial
representatives, so they apply at the selected radius
$t(x)$. Subtracting $\log A$ proves
\eqref{eq:gain-height}.

Set
\[
 \alpha=1-\frac{\varepsilon}{4\pi}\in(1/2,1),
 \qquad
 G=\left\{x\in D_R:
 \widetilde F_x(s(x))<-\frac{\varepsilon}{2}s(x)\right\}.
\]
On $G$, \eqref{eq:gain-height} gives
\[
 v(x)\le C(1+\mathcal Mg(x))^\alpha.
\]
Since $(\mathcal Mg)^b\le\mathcal M(g^b)$, the weak
$(1,1)$ maximal inequality \cite[Chapter~I]{Stein}
implies
\[
 |\{x\in D_R:\mathcal Mg(x)>\lambda\}|
 \le C_b\lambda^{-b}
 \qquad(\lambda>0).
\]
Integration over the level sets therefore yields
\[
 \int_G v^{b'}\,dx\le C
 \qquad\text{whenever }\alpha b'<b.
\]
On $D_R\setminus G$, partition the points according to
\[
 T\le s(x)<T+\log2,
 \qquad T=k\log2.
\]
For sufficiently large $T$, monotonicity gives
\[
 \widetilde F_x(T)
 \ge\widetilde F_x(s(x))
 \ge-\frac{\varepsilon}{2}s(x)
 \ge-\varepsilon T.
\]
Hence \eqref{eq:gain-area} bounds the area of this part
by $Ce^{-(2-\sigma)T}$.
Moreover,
$\widetilde F_x(s)\le\widetilde F_x(0)\le C$, so
\eqref{eq:gain-height} gives $v(x)\le Ce^T$ there.
Its contribution to the $L^{b'}$ integral is therefore
bounded by
\[
 C\sum_{k\ge k_0}
 e^{-(2-\sigma-b')k\log2},
\]
which converges when $b'<2-\sigma$.
The remaining finitely many scales are bounded directly
by \eqref{eq:gain-height}.

We have thus obtained a uniform $L^{b'}(D_R)$ estimate
from a uniform $L^b(D_{R'})$ estimate whenever
\[
 \alpha b'<b,
 \qquad
 b'<2-\sigma.
\]
Starting with $b_0=1$, define
\[
 b_{m+1}=\min\left\{p,\frac{b_m}{\sqrt\alpha}\right\}.
\]
This sequence reaches $p$ after finitely many steps,
and both strict inequalities hold at each step.
Applying the preceding estimate on nested disks
from $D_7$ to $D_4$ proves the assertion.
\end{proof}

\begin{proposition}\label{prop:every-lower-density}
For every $\Lambda>0$, there exists $C_\Lambda<\infty$ such that
every stationary weak extension solution $U$ on $B_2^+$ with
$E(U)\leq\Lambda$ satisfies
\[
\sup_{\substack{a\in D_1\\0<r<1/4}}
\bigl(d_U(a,r)+p_U(a,r)\bigr)\leq C_\Lambda.
\]
\end{proposition}

\begin{proof}
Write $P=P(U)$ and let $c$ be the mean of $U$ on $B_2^+$.
The Poincar\'e and trace inequalities
\cite[Chapter~9]{Brezis}, followed by Jensen's inequality on $D_1$,
give
\[
\|U-c\|_{H^1(B_2^+)}
+\|u-c\|_{L^2(D_1)}
\leq C\sqrt{\Lambda},
\qquad
c\leq \log(P/\pi)+C\sqrt{\Lambda}.
\]
For fixed $\rho,t>0$ with $\rho+t<2$, the trace estimate on
$S_t^+(b)$ is uniform for $b\in D_\rho$.
Using $d_U(b,t)\leq\Lambda/t$ and $p_U(b,t)\geq0$ in
\eqref{i:eq:mono-functional}, we obtain
\begin{equation}\label{eq:relative-outer-bound}
\sup_{b\in D_\rho}\mathcal F_U(b,t)
\leq 2\pi\log P+C_{\rho,t,\Lambda}.
\end{equation}
In particular, since $P\leq\Lambda$, the left-hand side is
bounded by $C_\Lambda$ for $\rho=3/2$ and $t=R_0:=1/4$.

We first prove the bound for $d_U$.
Suppose otherwise. Then there exist solutions $V_j$ with
$E(V_j)\leq\Lambda$, points $a_j\in D_1$, and numbers
$M_j\to\infty$ such that
\[
\sup_{s\geq0}d_j(s)>M_j,
\qquad
d_j(s):=d_{V_j}(a_j,R_0e^{-s}).
\]
Let $p_j,q_j,B_j,\Phi_j$ denote the corresponding radial
quantities, and let $S_j$ be the first time at which
$d_j(S_j)=M_j$.
Since $d_j(0)\leq4\Lambda$ and $d_j'\leq4\pi$ by
\eqref{eq:radial-energy-slope},
\[
S_j\geq\frac{M_j-4\Lambda}{4\pi}\longrightarrow\infty.
\]
Set $s_j=S_j-6$. Integrating
\eqref{eq:radial-energy-slope} and using the definition of $S_j$
give, for all sufficiently large $j$,
\[
\int_{s_j-6}^{s_j+6}(B_j+q_j)\,ds\leq24\pi,
\qquad
d_j(s_j)\geq M_j-24\pi.
\]
By \eqref{eq:gain-radial}, the first estimate bounds
$\int_{s_j-6}^{s_j+6}p_j\,ds$.
Moreover, $p_j'\leq p_j$, so integration over the preceding
unit interval yields
\[
p_j(s_j-\log16)\leq C.
\]

Put
\[
r_j=R_0e^{-s_j},
\qquad
U_j(X)=V_j((a_j,0)+r_jX)+\log r_j,
\qquad
f_j=e^{\operatorname{Tr}U_j}.
\]
Then
\[
\int_{D_{16}}f_j\,dx
=16p_j(s_j-\log16)\leq C.
\]
For $b\in D_8$ and all sufficiently large $j$, scaling,
monotonicity, and \eqref{eq:relative-outer-bound} give
\[
\mathcal F_{U_j}(b,1)
=\mathcal F_{V_j}(a_j+r_jb,r_j)
\leq\mathcal F_{V_j}(a_j+r_jb,R_0)
\leq C_\Lambda.
\]
Proposition~\ref{prop:gain-local}, applied with $A_j=1$,
therefore implies
\[
\sup_j\|f_j\|_{L^{4/3}(D_4)}<\infty.
\]

The Hardy--Littlewood--Sobolev inequality
\cite[Chapter~V, Section~1]{Stein}, applied to the energy
representation of the Newtonian potential, gives the standard
estimate
\begin{equation}\label{eq:Newton-energy-trace}
\|\nabla N[g]\|_{L^2(\mathbb R^3)}
\leq C\|g\|_{L^{4/3}(\mathbb R^2)}
\end{equation}
for every compactly supported $g\in L^{4/3}(\mathbb R^2)$.
Choose $0\leq\xi\leq1$ in $C_c^\infty(D_4)$ with $\xi=1$
on $D_3$, and set
\[
N_j=N[\xi f_j],
\qquad
H_j=U_j^{\mathrm e}-N_j.
\]
Thus $\|\nabla N_j\|_{L^2(\mathbb R^3)}\leq C$, and the
reflected weak equation shows that $H_j$ is harmonic in $B_3$.

The bound for $q_j$ also gives
\[
\begin{aligned}
\int_{B_2\setminus B_1}
|\partial_{|X|}U_j^{\mathrm e}|^2\,dX
&=
2\int_1^2\int_{\mathbb S^2_+}
\bigl|1+\partial_s\Phi_j(s_j-\log\rho,\omega)\bigr|^2
\,d\sigma\,d\rho\\
&\leq C.
\end{aligned}
\]
Consequently,
$\|\partial_{|X|}H_j\|_{L^2(B_2\setminus B_1)}\leq C$.
For $1<\rho<2$, Green's identity and the trace--Poincar\'e
inequality on $B_\rho$ give
\[
\int_{B_\rho}|\nabla H_j|^2\,dX
\leq C\rho\int_{\partial B_\rho}
|\partial_{|X|}H_j|^2\,dS.
\]
Integrating in $\rho$ yields
\[
\int_{B_1}|\nabla H_j|^2\,dX
\leq C\int_{B_2\setminus B_1}
|\partial_{|X|}H_j|^2\,dX
\leq C.
\]
Together with the estimate for $N_j$, this implies
\[
d_j(s_j)=\int_{B_1^+}|\nabla U_j|^2\,dX\leq C,
\]
contrary to $d_j(s_j)\geq M_j-24\pi\to\infty$.

Finally, for $a\in D_1$ and $0<r<1/8$,
\eqref{eq:log-cutoff-bound} and the bound just proved give
\[
p_U(a,r)\leq C\sqrt{d_U(a,2r)}\leq C_\Lambda.
\]
For $1/8\leq r<1/4$, we instead use
$p_U(a,r)\leq8P(U)\leq8\Lambda$.
This completes the proof.
\end{proof}

\section{Boundary regularity, compactness and the structure of singularities}
\label{sec:boundary-regularity}
In this section, we prove Theorem~\ref{thm:regularity-main} by estimating the harmonic and potential parts of a solution separately. Furthermore, we prove the regularity criterion in
Theorem~\ref{thm:smallboundary} and the compactness alternatives
in Theorem~\ref{thm:alternative} by applying the estimates of
Lemma~\ref{lem:normalized-integrability}.  Finally, we establish Theorem~\ref{thm:density-alternative}\textup{(ii)} and Corollary~\ref{cor:separation}.

Let $U_j\in H^1(B_2^+)$ satisfy \eqref{eq:weak}, with
trace $u_j$ and $e^{u_j}\in L^1(D_2)$, and set
$f_j=e^{u_j}$ and $E_j=E(U_j)$.
Define
\[
 \mathcal X
 =\left\{
 Z\in H^1(B_2^+):
 \operatorname{Tr}Z=0\text{ on }S_2^+
 \right\}.
\]
The restrictions of functions in $C_c^\infty(B_2)$
are dense in $\mathcal X$.
By Poincar\'e's inequality, the gradient norm is
equivalent to the $H^1$ norm on this space.

\begin{lemma}\label{ii:lem:p2-bounded-tests}
For every $Z\in\mathcal X\cap L^\infty(B_2^+)$,
\begin{equation}\label{ii:eq:p2-bounded-test}
 \int_{B_2^+}\nabla U_j\cdot\nabla Z\,dX
 =\int_{D_2}f_j\operatorname{Tr}Z\,dx.
\end{equation}
\end{lemma}

\begin{proof}
Smooth approximation followed by a fixed smooth
bounded truncation gives test functions $Z_k$
converging to $Z$ in $H^1(B_2^+)$, with a uniform
$L^\infty$ bound.
After passage to a subsequence, their traces converge
almost everywhere on $D_2$.
Passing to the limit in \eqref{eq:weak}, using
$H^1$ convergence and dominated convergence, proves
\eqref{ii:eq:p2-bounded-test}.
\end{proof}

\begin{proposition}\label{ii:prop:p2-decomposition}
There exists a unique $V_j\in\mathcal X$ such that
\begin{equation}\label{ii:eq:p2-projection}
 \int_{B_2^+}\nabla V_j\cdot\nabla Z\,dX
 =\int_{B_2^+}\nabla U_j\cdot\nabla Z\,dX
 \qquad\text{for every }Z\in\mathcal X.
\end{equation}
\YZrevisioncolour{black}Set
\YZrevisioncolour{black}\[
 H_j=U_j-V_j,
 \qquad
 v_j=\operatorname{Tr}V_j,
 \qquad
 h_j=\operatorname{Tr}H_j.
\]
\YZrevisioncolour{black}Then $V_j\ge0$, while $H_j$ has zero Neumann data
on $D_2$ and extends evenly to a harmonic function
on $B_2$. Moreover,
\YZrevisioncolour{black}\begin{equation}\label{ii:eq:p2-orthogonality}
 \begin{aligned}
 &\int_{B_2^+}\nabla H_j\cdot\nabla V_j\,dX=0,\\
 &\int_{B_2^+}|\nabla U_j|^2\,dX
  =\int_{B_2^+}|\nabla H_j|^2\,dX
   +\int_{B_2^+}|\nabla V_j|^2\,dX,
 \end{aligned}
\end{equation}
\YZrevisioncolour{black}and
\YZrevisioncolour{black}\begin{equation}\label{ii:eq:p2-boundary-energy}
 \begin{aligned}
 &\int_{D_2}f_jv_j\,dx
  =\int_{B_2^+}|\nabla V_j|^2\,dX\le E_j,\\
 &\|V_j\|_{H^1(B_2^+)}\le C\sqrt{E_j},
 \end{aligned}
\end{equation}
\YZrevisioncolour{black}where $C$ is independent of $j$.
\end{proposition}

\YZrevisioncolour{black}\begin{proof}
\YZrevisioncolour{black}The Lax--Milgram theorem
\cite[Corollary~5.8]{Brezis}, applied to the continuous
functional
\YZrevisioncolour{black}\[
 Z\longmapsto
 \int_{B_2^+}\nabla U_j\cdot\nabla Z\,dX,
\]
\YZrevisioncolour{black}gives the unique solution of
\eqref{ii:eq:p2-projection}.
Thus $H_j$ is orthogonal to $\mathcal X$ in the
gradient inner product. This proves
\eqref{ii:eq:p2-orthogonality} and shows that the
even reflection of $H_j$ is harmonic in $B_2$.

\YZrevisioncolour{black}By Lemma~\ref{ii:lem:p2-bounded-tests} and
\eqref{ii:eq:p2-projection}, the equation for $V_j$
can be tested with bounded functions in $\mathcal X$.
For $k>0$, write $T_k(s)=\min\{s,k\}$ for $s\ge0$,
and let $V_j^-=\max\{-V_j,0\}$.
Testing with $T_k(V_j^-)$ gives
\YZrevisioncolour{black}\[
 -\int_{\{-k<V_j<0\}}|\nabla V_j|^2\,dX
 =\int_{D_2}f_jT_k(v_j^-)\,dx\ge0.
\]
\YZrevisioncolour{black}Letting $k\to\infty$ and using the zero trace on
$S_2^+$ yields $V_j\ge0$.

\YZrevisioncolour{black}Testing next with $T_k(V_j)$ gives
\YZrevisioncolour{black}\[
 \int_{\{V_j<k\}}|\nabla V_j|^2\,dX
 =\int_{D_2}f_jT_k(v_j)\,dx.
\]
\YZrevisioncolour{black}Monotone convergence proves the boundary energy
identity in \eqref{ii:eq:p2-boundary-energy}.
The remaining bounds follow from
\eqref{ii:eq:p2-orthogonality} and Poincar\'e's inequality.
\end{proof}

\YZrevisioncolour{black}\begin{lemma}\label{ii:lem:Green}
\YZrevisioncolour{black}Let $V$ be the potential associated with a weak solution
$U$, and set $f=e^u$ and $v=\operatorname{Tr}V$.
Let $G_2$ be the Dirichlet Green function of $B_2$.
The even reflection $V^{\mathrm e}(x,t)=V(x,|t|)$ satisfies
\YZrevisioncolour{black}\begin{equation}\label{ii:eq:Green}
 0\le V^{\mathrm e}(X)
 =2\int_{D_2}G_2(X,(y,0))f(y)\,dy
 \le C\int_{D_2}\frac{f(y)}{|X-(y,0)|}\,dy
\end{equation}
\YZrevisioncolour{black}for almost every $X\in B_2$.
The same formula and bound hold for $v(x)$ with
$X=(x,0)$, for almost every $x\in D_2$.
\end{lemma}

\YZrevisioncolour{black}\begin{proof}
\YZrevisioncolour{black}Set $f_n=\min\{f,n\}$, and let $V_n\in\mathcal X$
solve the mixed problem with Neumann data $f_n$.
Even reflection and the Green representation formula give
\YZrevisioncolour{black}\[
 V_n^{\mathrm e}(X)
 =2\int_{D_2}G_2(X,(y,0))f_n(y)\,dy.
\]
\YZrevisioncolour{black}This identity follows by testing against the solution of
$-\Delta Z=\zeta$ in $B_2$, with zero Dirichlet boundary
values, for $\zeta\in C_c^\infty(B_2)$.
Since $f_n$ is bounded, the displayed potential is
continuous in $B_2$. Its restriction to $D_2$ therefore
equals $v_n=\operatorname{Tr}V_n$.

\YZrevisioncolour{black}Comparison using bounded truncations gives
$0\le V_n\le V$. Testing the equation for $V-V_n$
with its bounded truncations then yields
\YZrevisioncolour{black}\[
 \int_{B_2^+}|\nabla(V-V_n)|^2\,dX
 =\int_{D_2}(f-f_n)(v-v_n)\,dx
 \le\int_{D_2}(f-f_n)v\,dx
 \longrightarrow0.
\]
\YZrevisioncolour{black}Here the last step follows from
$fv\in L^1(D_2)$, established in
\eqref{ii:eq:p2-boundary-energy}.
Hence $V_n\to V$ in $H^1(B_2^+)$ and
$v_n\to v$ in $L^2(D_2)$.
Passing to an almost everywhere convergent subsequence
and applying monotone convergence to the Green integrals
proves both representations. Finally, the standard bound
\[
 0\le G_2(X,Y)\le\frac{1}{4\pi|X-Y|}
\]
gives the asserted estimate.
\end{proof}

\begin{lemma}
\label{lem:normalized-integrability}
\label{lem:entropy}
Let $U=H+V$ be the decomposition in
Proposition~\ref{ii:prop:p2-decomposition}, and assume that
$U$ is a stationary weak solution with $E=E(U)\leq\Lambda$.
Set $P=P(U)$ and $c=H(0)$.
For every $0<\rho<2$, $1\leq p<2$, and integer $k\geq0$,
\begin{align}
\|H-c\|_{C^k(\overline{B_\rho^+})}
&\leq C_{\rho,k}\sqrt E,
&
c&\leq\log(P/\pi)+C\sqrt E,
\label{eq:h-osc}\\
\|e^u\|_{L^p(D_\rho)}
+\|V\|_{H^1(B_\rho^+)}
&\leq C_{\rho,p,\Lambda}P.
\label{eq:bounded-energy-integrability}
\end{align}
\end{lemma}

\begin{proof}
The even reflection of $H$ is harmonic in $B_2$ and has
mean $c$. Thus \eqref{ii:eq:p2-orthogonality},
Poincar\'e's inequality, and interior harmonic estimates
give the first inequality in \eqref{eq:h-osc}.
Since $V\geq0$, we have $u\geq h\geq c-C\sqrt E$ on $D_1$.
Consequently,
\[
P\geq\pi e^{c-C\sqrt E},
\]
which proves the second inequality.

Fix $\rho<2$ and choose $t>0$ such that $\rho+16t<2$.
For $a\in\overline{D_\rho}$, apply
Proposition~\ref{prop:gain-local} to $U_{a,t}$ with $A=P/t$.
Indeed, its boundary exponential satisfies
\[
\int_{D_{16}}e^{u_{a,t}}\,dx\leq A\leq\Lambda/t,
\]
while scaling and \eqref{eq:relative-outer-bound} give
\[
\sup_{b\in D_8}
\left(\mathcal F_{U_{a,t}}(b,1)-2\pi\log A\right)
\leq C_{\rho,t,\Lambda}.
\]
Rescaling the conclusion of
Proposition~\ref{prop:gain-local} and covering $D_\rho$
by finitely many disks $D_{4t}(a)$ yield
\[
\|e^u\|_{L^p(D_\rho)}\leq C_{\rho,p,\Lambda}P.
\]

To estimate $V$, choose $\rho<\rho'<\rho''<2$ and
$0\leq\chi\leq1$ in $C_c^\infty(D_{\rho''})$ with
$\chi=1$ on $D_{\rho'}$. Set
\[
Q=N[\chi e^u],
\qquad
W=V^{\mathrm e}-Q.
\]
The preceding estimate with $p=4/3$ and
\eqref{eq:Newton-energy-trace} give
\[
\|\nabla Q\|_{L^2(\mathbb R^3)}
\leq C_{\rho,\Lambda}P.
\]
Moreover, \eqref{ii:eq:Green} and the local $L^2$
integrability of the Newtonian kernel imply
\[
\|V^{\mathrm e}\|_{L^2(B_{\rho'})}
+\|Q\|_{L^2(B_{\rho'})}\leq C_\rho P.
\]
Since $W$ is harmonic in $B_{\rho'}$, the interior estimate
gives $\|W\|_{H^1(B_\rho)}\leq C_\rho P$.
Combining these bounds proves
\eqref{eq:bounded-energy-integrability}.
\end{proof}

We next prove Theorem~\ref{thm:regularity-main}
by deriving decay of the scaled energy.

\begin{proof}[Proof of Theorem~\ref{thm:regularity-main}]
Write $E=E(U)$, $P=P(U)$, and $U=H+V$, with traces
$u=h+v$. Assume first that $E\leq1$.
Lemma~\ref{lem:normalized-integrability} and the trace
inequality give
\[
\|e^u\|_{L^{4/3}(D_1)}
+\|v\|_{L^4(D_1)}\leq CP,
\qquad
\|e^h\|_{L^\infty(D_1)}\leq CP.
\]
Since $v\geq0$,
\[
0\leq e^u-e^h=e^u(1-e^{-v})\leq ve^u.
\]
Hence H\"older's inequality yields
\[
\int_{D_1}(e^u-e^h)\,dx\leq CP^2.
\]
The same lemma gives
\[
\|\nabla H\|_{L^\infty(B_1^+)}\leq C\sqrt E,
\qquad
\|\nabla V\|_{L^2(B_1^+)}\leq CP.
\]
Therefore, for $0<\theta<1/4$, using $P\leq E$, we obtain
\[
\begin{aligned}
\mathcal E_U(0,2\theta)
&\leq \frac{C}{\theta}
       \bigl(\theta^3E+\theta^2P+P^2\bigr)\\
&\leq C\left(\theta+\frac E\theta\right)
       \mathcal E_U(0,2).
\end{aligned}
\]

Fix $\alpha\in(0,1)$. Choose $\theta$ sufficiently small,
and then $\delta\in(0,1]$ sufficiently small, so that
\[
C\left(\theta+\frac{\delta}{\theta}\right)
\leq\theta^\alpha.
\]
Under rescaling from $B_R^+(a)$ to $B_2^+$, the total
energy becomes $2\mathcal E_U(a,R)$.
Thus, with $\varepsilon_0=\delta/2$, the preceding estimate
gives
\begin{equation}\label{ii:eq:conditional-one-scale}
\mathcal E_U(a,\theta R)
\leq\theta^\alpha\mathcal E_U(a,R)
\qquad\text{if }\mathcal E_U(a,R)\leq\varepsilon_0,
\end{equation}
whenever $B_R^+(a)\subset B_2^+$.

For $a\in D_{3/2}$, take $R_0=1/2$.
If $E\leq\varepsilon_0/2$, then
$\mathcal E_U(a,R_0)\leq2E\leq\varepsilon_0$.
Iteration of \eqref{ii:eq:conditional-one-scale} gives
\[
\mathcal E_U(a,\theta^kR_0)
\leq2E\theta^{k\alpha}.
\]
Comparing an arbitrary radius with two consecutive radii
in this sequence, we obtain
\begin{equation}\label{ii:eq:main-decay}
\int_{B_r^+(a)}|\nabla U|^2\,dX
+\int_{D_r(a)}e^u\,dx
\leq C_\alpha E r^{1+\alpha},
\qquad
a\in D_{3/2},\quad 0<r\leq1/2.
\end{equation}

Now fix $\alpha=1/2$ and choose
\[
\varepsilon_*
\leq\min\left\{1,\frac{\varepsilon_0(1/2)}2\right\}.
\]
For $E\leq\varepsilon_*$ and $X=(x,t)\in B_{5/4}^+$,
the Green representation and \eqref{ii:eq:main-decay} give
\begin{equation}\label{ii:eq:conditional-V-infty}
\begin{aligned}
0\leq V(X)
&\leq CP+
C\int_0^{1/4}
\frac{\displaystyle\int_{D_s(x)}e^u\,dy}{s^2}\,ds\\
&\leq CP+CE\int_0^{1/4}s^{-1/2}\,ds
\leq CE.
\end{aligned}
\end{equation}
The same estimate holds for the trace $v$.
By \eqref{eq:h-osc}, $e^h\leq CP$ on $D_{5/4}$.
Consequently,
\[
e^u=e^{h+v}\leq CP
\qquad\text{on }D_{5/4}.
\]
The local H\"older estimates for Newtonian and Poisson
potentials \cite[Chapters~III and~V]{Stein}, applied to
the Green representation, now yield
\begin{equation}\label{ii:eq:conditional-V-P}
\|V\|_{C^{0,\gamma}(\overline{B_{9/8}^+})}
\leq C_\gamma
\bigl(P+\|e^u\|_{L^\infty(D_{5/4})}\bigr)
\leq C_\gamma P,
\qquad 0<\gamma<1.
\end{equation}
In particular, the asserted $L^\infty$ bound for $V$
follows. The energy estimate
\[
\int_{B_1^+}|\nabla V|^2\,dX\leq CP^2
\]
is already contained in
\eqref{eq:bounded-energy-integrability} with $\Lambda=1$.

Finally, \eqref{ii:eq:conditional-V-P} and the smoothness
of $H$ imply that $u$, and hence $e^u$, is locally
H\"older continuous on $D_1$.
The local Neumann Schauder estimates \cite{ADN},
followed by iteration, give smoothness up to $D_1$.
\end{proof}

Next,we  proves the regularity criterion in
Theorem~\ref{thm:smallboundary} and the compactness alternatives
in Theorem~\ref{thm:alternative}, using the estimates of
Lemma~\ref{lem:normalized-integrability}.

\begin{proof}[Proof of Theorem~\ref{thm:smallboundary}]
Write $P=P(U)$ and restrict to $P\leq1$, so that
$E(U)\leq\Lambda+1$.
By Lemma~\ref{lem:normalized-integrability} and the decomposition
$U=H+V$, for $a\in D_1$ and $0<r<1/8$,
\[
\begin{aligned}
E(U_{a,r})
&=\frac1r\left(
\int_{B_{2r}^+(a)}|\nabla U|^2\,dX
+\int_{D_{2r}(a)}e^u\,dx\right)\\
&\leq C_\Lambda r^2
+\frac{C_\Lambda P^2+P}{r}.
\end{aligned}
\]
Choose $r=r(\Lambda)>0$ sufficiently small, and then
$\delta(\Lambda)\in(0,1]$ sufficiently small, so that the
right-hand side is at most $\varepsilon_*$ whenever
$P\leq\delta(\Lambda)$.
Theorem~\ref{thm:regularity-main}, applied to $U_{a,r}$,
gives smoothness near $a$ and
\[
\|e^u\|_{L^\infty(D_r(a))}
\leq Cr^{-2}\int_{D_{2r}(a)}e^u\,dx
\leq C_\Lambda P.
\]
Since $r$ is independent of $a\in D_1$, the conclusion follows.
\end{proof}

\begin{proof}[Proof of Theorem~\ref{thm:alternative}]
Write $U_j=H_j+V_j$, and set
\[
c_j=H_j(0),\qquad
W_j=U_j-c_j,\qquad
f_j=e^{u_j}.
\]
By \eqref{eq:h-osc}, the sequence $(c_j)$ is bounded above.
After passing to a subsequence, either $c_j\to c\in\mathbb R$
or $c_j\to-\infty$.
The decomposition estimates and the mean-value property
for $H_j^{\mathrm e}$ give a uniform $H^1(B_2^+)$ bound
for $W_j$. Hence, after further extraction,
\[
\begin{aligned}
W_j&\rightharpoonup W
&&\text{in }H^1(B_2^+),\\
W_j&\longrightarrow W
&&\text{in }L^2(B_2^+),\\
\operatorname{Tr}W_j&\longrightarrow\operatorname{Tr}W
&&\text{almost everywhere on }D_2.
\end{aligned}
\]
Set $f=e^{c+\operatorname{Tr}W}$ when $c_j\to c\in\mathbb R$,
and $f=0$ when $c_j\to-\infty$.
Since
\[
f_j=e^{c_j}\exp(\operatorname{Tr}W_j),
\]
we have $f_j\to f$ almost everywhere, and Fatou's lemma gives
$f\in L^1(D_2)$.
For every $\rho<2$ and $1\leq p<q<2$,
Lemma~\ref{lem:normalized-integrability} bounds $(f_j)$
in $L^q(D_\rho)$. Vitali's theorem therefore yields
\[
f_j\longrightarrow f
\qquad\text{strongly in }L^p(D_\rho),
\qquad 1\leq p<2.
\]
Passing to the limit in the weak equation shows that
$W$ is harmonic in $B_2^+$ with Neumann datum $f$ on $D_2$.

To prove strong convergence of the gradients, fix
$0<\rho<\rho'<2$ and choose $\eta\in C_c^\infty(B_{\rho'})$
with $\eta=1$ on $B_\rho$.
Testing the difference of the weak equations with
$\eta^2(W_j-W)$, and using the trace inequality and
Young's inequality, gives
\[
\begin{aligned}
\int_{B_\rho^+}|\nabla(W_j-W)|^2\,dX
\leq C_{\rho,\rho'}\Bigl(
&\|W_j-W\|_{L^2(B_{\rho'}^+)}^2\\
&+\|f_j-f\|_{L^{4/3}(D_{\rho'})}^2
\Bigr)
\longrightarrow0.
\end{aligned}
\]
Thus $W_j\to W$ strongly in $H^1(B_\rho^+)$ for every $\rho<2$.

If $c_j\to c\in\mathbb R$, set $U=W+c$.
The preceding convergence allows passage to the limit in
both the weak equation and \eqref{eq:stationarity}.
Hence $U$ is a stationary weak solution.

If $c_j\to-\infty$, harmonic compactness gives, after extraction,
\[
H_j-c_j\rightharpoonup H
\quad\text{in }H^1(B_2^+),
\]
with locally smooth convergence up to $D_2$, where
$H^{\mathrm e}$ is harmonic in $B_2$ and $H(0)=0$.
Consequently, $V_j\rightharpoonup V_*=W-H$ in $H^1(B_2^+)$.
Since $f_j\to0$ locally in $L^1(D_2)$, the even reflection
$V_*^{\mathrm e}$ is harmonic in $B_2$.
The zero trace of $V_j$ on $S_2^+$ passes to the weak limit,
so $V_*^{\mathrm e}\in H_0^1(B_2)$ and therefore $V_*=0$.
It follows that $W=H$ and
\[
V_j\longrightarrow0
\qquad\text{strongly in }H^1(B_\rho^+)
\quad\text{for every }\rho<2.
\]

It remains to establish smooth convergence near the flat boundary.
In the finite case, let $a$ be a regular point of $U$;
in the other case, let $a\in D_2$ be arbitrary.
Since $W$ is smooth near $a$, we may choose $r>0$ with
$B_{2r}^+(a)\subset B_2^+$ such that
\[
\frac1r\left(
\int_{B_{2r}^+(a)}|\nabla W|^2\,dX
+\int_{D_{2r}(a)}f\,dx
\right)<\frac{\varepsilon_*}{2}.
\]
Strong convergence then gives
$E((U_j)_{a,r})<\varepsilon_*$
for all sufficiently large $j$.
Theorem~\ref{thm:regularity-main} yields smoothness of $U_j$
near $a$ and a uniform local bound for $f_j$.

The potential estimate \eqref{ii:eq:conditional-V-P},
applied after rescaling, together with the harmonic estimates
and the local $L^2$ bound for $W_j$, gives uniform H\"older
bounds for $W_j$ on smaller closed half-balls.
Since
\[
-\partial_tW_j=e^{c_j}\exp(\operatorname{Tr}W_j)
\qquad\text{on }D_2,
\]
and $(e^{c_j})$ is bounded, the local Neumann Schauder
estimates \cite{ADN} give uniform bounds of every order
by iteration.
The strong $L^2$ convergence identifies the smooth limit
as $W$. Interior smooth convergence follows from harmonicity.
Finite coverings give the asserted convergence on compact sets.
When $c_j\to-\infty$, the local uniform bounds for $W_j$
and its trace also give the two uniform limits in
\eqref{eq:collapse}.
\end{proof}

Next, we prove that every singular point has tangent $U_0$ and that
the singular set is locally finite, with uniform separation
under a fixed energy bound. This completes the proofs of
Theorem~\ref{thm:density-alternative}\textup{(ii)}
and Corollary~\ref{cor:separation}.

\begin{lemma}\label{lem:singular-center-compactness}
For every $\Lambda>0$, there exists $C_\Lambda<\infty$
such that every stationary weak solution $V$ on $B_2^+$
with
\[
E(V)\leq\Lambda,
\qquad
0\in\Sing(\operatorname{Tr}V)
\]
satisfies
\[
\|V\|_{H^1(B_2^+)}\leq C_\Lambda.
\]
Every sequence of such solutions admits a subsequence
in the finite-limit alternative of
Theorem~\ref{thm:alternative}, whose limit remains singular
at the origin.
\end{lemma}

\begin{proof}
Let $c$ denote the value at the origin of the harmonic
part in the decomposition of $V$.
By \eqref{eq:h-osc}, $c$ is bounded above in terms of $\Lambda$.
A sequence with $c_j\to-\infty$ would, by
Theorem~\ref{thm:alternative}, be smooth near the origin
for all sufficiently large $j$, contradicting the prescribed
singularity. Thus $c$ is also uniformly bounded below.

The mean-value property, Poincar\'e's inequality, and the
decomposition estimates now give the asserted $H^1$ bound.
Theorem~\ref{thm:alternative} supplies a subsequence in its
finite-limit alternative. Its limit cannot be regular at
the origin, since local smooth convergence would again
contradict the singularity of the approximating solutions.
\end{proof}

\begin{proof}[Proof of
Theorem~\ref{thm:density-alternative}\textup{(ii)}]
The energy estimate \eqref{eq:main-interior-energy}
and the stated $L^p$ bound follow from
Proposition~\ref{prop:every-lower-density}
and Lemma~\ref{lem:normalized-integrability}, respectively.

Fix a singular point. After translation and a fixed
rescaling, assume that it is the origin and that $U$
is defined on $B_2^+$. Write $U_r=U_{0,r}$.
For sufficiently small $r$,
\[
E(U_r)
=2\bigl(d_U(0,2r)+p_U(0,2r)\bigr)\leq C.
\]
Since the trace of $U_r$ is singular at the origin,
Lemma~\ref{lem:singular-center-compactness} gives a uniform
$H^1(B_2^+)$ bound. Applying the same argument after a fixed
dilation gives uniform bounds on every fixed half-ball
as $r\to0$.

The trace estimate on $S_1^+$ therefore bounds
\[
\mathcal F_U(0,r)=\mathcal F_{U_r}(0,1)
\]
from below. By monotonicity,
\[
\ell:=\lim_{r\to0}\mathcal F_U(0,r)\in\mathbb R.
\]
For any sequence $r_j\to0$,
Theorem~\ref{thm:alternative} and a diagonal extraction
give an entire stationary weak extension $U_\infty$,
with strong $H^1$ convergence on bounded half-balls
and local $L^1$ convergence of the boundary exponentials.
For $0<\alpha<\beta$, the monotonicity identity gives
\[
\int_{B_\beta^+\setminus B_\alpha^+}
\frac1{|X|}
\left(\partial_{|X|}U_{r_j}+\frac1{|X|}\right)^2\,dX
=
\mathcal F_U(0,\beta r_j)-\mathcal F_U(0,\alpha r_j)
\longrightarrow0.
\]
Passing to the limit shows that $U_\infty$ is logarithmically
homogeneous. Part~\textup{(i)} yields $U_\infty=U_0$.
Since every sequence admits a subsequence with this same
limit, the convergence holds as $r\to0$.

Theorem~\ref{thm:alternative} also gives locally smooth
convergence up to the flat boundary away from the origin.
The asserted trace asymptotic follows from this convergence
on the unit boundary circle. The two density limits follow
from strong convergence and
\eqref{i:eq:homogeneous-energy-values}.
If distinct singular points $a_j$ converged to the origin,
the rescaling with $r_j=|a_j|$ would have a singular point
on the unit boundary circle. This contradicts eventual
regularity near that circle.
Thus every singular point is isolated.
Since $\Sing(u)$ is relatively closed, it is locally finite;
in particular,
\[
\dim_{\mathrm H}\Sing(u)=0
\qquad\text{if }\Sing(u)\neq\varnothing.
\]
\end{proof}

We conclude the section by proving Corollary~\ref{cor:separation}.
\begin{proof}[Proof of Corollary~\ref{cor:separation}]
Assume, for contradiction, that the asserted separation fails.
Then there exist stationary weak solutions $U_j$ on $B_2^+$
with $E(U_j)\leq\Lambda$ and distinct singular points
$a_j,b_j\in D_1$ such that
\[
r_j:=|a_j-b_j|\longrightarrow0.
\]
After translation, dilation by $r_j$, and a rotation of the
flat coordinates, the rescaled solutions $V_j$ are singular
at $0$ and $e_1$ and are defined on expanding half-balls.
For every fixed $R>0$ and all sufficiently large $j$,
Proposition~\ref{prop:every-lower-density} gives
\[
d_{V_j}(0,R)+p_{V_j}(0,R)
=
d_{U_j}(a_j,r_jR)+p_{U_j}(a_j,r_jR)
\leq C_\Lambda.
\]

Lemma~\ref{lem:singular-center-compactness} and
Theorem~\ref{thm:alternative}, applied on successively larger
half-balls, give an entire stationary weak limit $V$.
The convergence is locally strong in $H^1$, and the boundary
exponentials converge locally in $L^1$.
Both $0$ and $e_1$ remain singular, since convergence near
a regular limit point would be eventually smooth.
Moreover,
\[
\sup_{R>0}\bigl(d_V(0,R)+p_V(0,R)\bigr)\leq C_\Lambda.
\]

Set $c_*=\mathcal F_{U_0}(0,1)$.
The tangent convergence already proved gives
\[
\lim_{R\to0}\mathcal F_V(0,R)=c_*.
\]
The uniform scaled energy bound and
Lemma~\ref{lem:singular-center-compactness}, applied to
$V_{0,R}$, also give
\[
\sup_{R>0}\|V_{0,R}\|_{H^1(B_2^+)}<\infty.
\]
Hence the trace estimate bounds $\mathcal F_V(0,R)$
from above, so its monotone limit at infinity is finite.

Apply the preceding compactness and monotonicity argument
to $V_{0,R_j}$ along a sequence $R_j\to\infty$.
A subsequential limit is logarithmically homogeneous
and therefore equals $U_0$ by
Theorem~\ref{thm:density-alternative}\textup{(i)}.
Strong $H^1$ convergence on $B_2^+$, convergence of the
traces on $S_1^+$, and $L^1$ convergence of the boundary
exponentials on $D_1$ imply
\[
\lim_{R\to\infty}\mathcal F_V(0,R)=c_*.
\]
Thus $\mathcal F_V(0,\cdot)$ has the same limit at zero
and at infinity. Monotonicity makes it constant, and the
monotonicity identity makes $V$ logarithmically homogeneous.
The classification gives $V=U_0$, contradicting the
singularity at $e_1$.
\end{proof}

\section{Asymptotic expansion and optimal rates}
\label{sec:spectral-asymptotics}
We prove the expansion and optimal rates in
Theorem~\ref{cor:second-mode-density-asymptotics} at every singular
point. Theorem~\ref{thm:density-alternative} gives the initial
convergence to $U_0$.
Recall the Robin operator on $M=\mathbb S^2_+$,
\YZrevisioncolour{black}\begin{equation}\label{eq:rate-Robin-operator}
 L=-\Delta_M,\qquad
 \mathcal D(L)=
 \{\phi\in H^2(M):\partial_\nu\phi=\phi
                   \text{ on }\partial M\}.
\end{equation}
For sufficiently large $c$, the operator $(L+cI)^{-1}$
is compact and self-adjoint.
The spectral theorem \cite[Theorem~6.11]{Brezis}
therefore gives an orthonormal eigenbasis of $L^2(M)$.
The eigenvalues are bounded below and tend to $+\infty$,
and elliptic regularity gives smoothness of the
eigenfunctions up to $\partial M$.
As in the introduction, let $\lambda_+$ be the smallest
positive eigenvalue and write
\begin{equation}\label{eq:rate-exponent}
 \gamma_+=\frac{\sqrt{1+4\lambda_+}-1}{2}.
\end{equation}

\YZrevisioncolour{black}Recall $\Phi_0(\omega)=-\log(1+\omega_3)$ and set
\YZrevisioncolour{black}\[
 \varphi_i(\omega)=\frac{\omega_i}{1+\omega_3},
 \qquad i=1,2.
\]

\YZrevisioncolour{black}\begin{lemma}
\label{lem:rate-angular-kernel}
\YZrevisioncolour{black}We have
\YZrevisioncolour{black}\[
 \ker L=\operatorname{span}\{\varphi_1,\varphi_2\}.
\]
\end{lemma}

\YZrevisioncolour{black}\begin{proof}
\YZrevisioncolour{black}Under the stereographic projection
\eqref{i:eq:stereographic-hemisphere}, a function in
$\ker L$ corresponds to a harmonic function on the unit
disk whose trace $\psi$ satisfies $|D|\psi=\psi$,
as in the proof of
Proposition~\ref{i:prop:homogeneous-classification}.
Since $|D|$ has Fourier symbol $|k|$, these traces are
precisely the linear combinations of $\cos\theta$ and
$\sin\theta$.
Their harmonic extensions are $\Re z$ and $\Im z$,
which correspond to $\varphi_1$ and $\varphi_2$.
\end{proof}

\YZrevisioncolour{black}\begin{lemma}
\label{lem:rate-cylinder-identities}
Let $U$ be a stationary weak extension solution whose trace $u$
is singular at the origin. Set
\YZrevisioncolour{black}\[
 s=-\log r,\qquad
 U(r\omega)=s+\Phi_0(\omega)+w(s,\omega).
\]
\YZrevisioncolour{black}Then $w$ is smooth on $(s_0,\infty)\times\overline M$
for some $s_0$, and converges uniformly to zero together
with all its derivatives as $s\rightarrow\infty$.
Moreover,
\YZrevisioncolour{black}\begin{equation}\label{eq:rate-cylinder-equation}
 w_{ss}-w_s+\Delta_Mw=0\quad\text{in }M,
 \qquad
 \partial_\nu w=e^w-1\quad\text{on }\partial M.
\end{equation}
\YZrevisioncolour{black}For $i=1,2$, we have
\YZrevisioncolour{black}\begin{equation}\label{eq:rate-stationary-identity}
 \int_M(w_s-w)\varphi_i\,d\sigma+\mathcal R_i(s)=0,
\end{equation}
\YZrevisioncolour{black}where
\YZrevisioncolour{black}\begin{align}
 \mathcal R_i(s)={}&
 \frac12\int_M
       \bigl(w_s^2-|\nabla_Mw|^2\bigr)\omega_i\,d\sigma
 -\int_M w_s(\nabla_Mw)_i\,d\sigma \notag\\
 &+\int_{\partial M}(e^w-1-w)\omega_i\,d\theta.
 \label{eq:rate-quadratic-remainder}
\end{align}
\YZrevisioncolour{black}For all sufficiently large $s$,
\YZrevisioncolour{black}\[
 |\mathcal R_i(s)|
 \le C\|w\|_{C^1([s,s+1]\times\overline M)}^2.
\]
\end{lemma}
\begin{proof}
The smooth convergence on rescaled closed half-annuli in
Theorem~\ref{thm:density-alternative} gives the asserted convergence
on unit cylinders.
Writing the equation for $U$ in polar coordinates and
using $\Delta_M\Phi_0=1$ and $\partial_\nu\Phi_0=1$
gives \eqref{eq:rate-cylinder-equation}.

\YZrevisioncolour{black}For $i=1,2$ and sufficiently small $r>0$, set
\YZrevisioncolour{black}\[
 \mathcal P_i(r)
 =\int_{S_r^+}
       \left(T(U)\frac{X}{|X|}\right)_i\,d\sigma
  +\int_{\partial D_r}e^u\frac{x_i}{r}\,d\ell.
\]
\YZrevisioncolour{black}Testing \eqref{eq:stationarity} with
$Y=e_i\eta(|X|)$ gives
\YZrevisioncolour{black}\[
 \int\eta'(r)\mathcal P_i(r)\,dr=0.
\]
\YZrevisioncolour{black}First taking $\eta$ compactly supported away from zero
shows that $\mathcal P_i$ is constant.
Taking $\eta$ compactly supported and equal to one near
zero then gives $\mathcal P_i=0$.

\YZrevisioncolour{black}We have
\YZrevisioncolour{black}\[
 r^2T(U)\omega
 =\frac12\bigl((1+w_s)^2
              -|\nabla_M(\Phi_0+w)|^2\bigr)\omega
  -(1+w_s)\nabla_M(\Phi_0+w).
\]
\YZrevisioncolour{black}Substituting this into $\mathcal P_i=0$, the constant
term vanishes because $U_0$ is stationary.
The terms linear in $w$ are
\YZrevisioncolour{black}\[
 \int_M w_s\varphi_i\,d\sigma
 -\int_M(1+\omega_3)
       \nabla_Mw\cdot\nabla_M\varphi_i\,d\sigma
 +\int_{\partial M}w\varphi_i\,d\theta.
\]
\YZrevisioncolour{black}Since
\YZrevisioncolour{black}\[
 \operatorname{div}_M
 \bigl((1+\omega_3)\nabla_M\varphi_i\bigr)
 =-\varphi_i,
 \qquad
 \partial_\nu\varphi_i=\varphi_i,
\]
\YZrevisioncolour{black}integration by parts reduces this expression to
$\int_M(w_s-w)\varphi_i\,d\sigma$.
The remaining terms are precisely
\eqref{eq:rate-quadratic-remainder}, proving
\eqref{eq:rate-stationary-identity}.
Finally, $w\rightarrow0$ and
$|e^w-1-w|\le Cw^2$ give the stated estimate.
\end{proof}

\YZrevisioncolour{black}\begin{lemma}
\label{lem:rate-linear-cylinder}
\YZrevisioncolour{black}Let $v$ be smooth on $(0,\infty)\times\overline M$ and satisfy
\YZrevisioncolour{black}\[
 v_{ss}-v_s+\Delta_Mv=0 \quad\text{in }M,
 \qquad
 \partial_\nu v=v \quad\text{on }\partial M,
\]
\YZrevisioncolour{black}together with
\YZrevisioncolour{black}\[
 \int_M(v_s-v)\varphi_i\,d\sigma=0
 \qquad(i=1,2).
\]
\YZrevisioncolour{black}If
\YZrevisioncolour{black}\[
 \sup_{\tau>0}
 \|v\|_{C^2([\tau,\tau+1]\times\overline M)}\le1,
\]
then
\begin{equation}\label{eq:rate-linear-tail}
 \sup_{\tau\ge s}
 \|v\|_{C^2([\tau,\tau+1]\times\overline M)}
 \le C e^{-\gamma_+(s-2)}
 \qquad(s\ge3),
\end{equation}
\YZrevisioncolour{black}where $C$ depends only on $M$.
A solution on $\mathbb R\times\overline M$ satisfying the same
equations and integral conditions, with uniformly bounded
$C^2$ norms on unit cylinders, is identically zero.
\end{lemma}

\begin{proof}
Let $(\psi_k)$ be the orthonormal eigenbasis fixed above,
with eigenvalues $\Lambda_k$ listed with multiplicity, and set
\[
 a_k(s)=\int_M v(s,\omega)\psi_k(\omega)\,d\sigma.
\]
Integration by parts using the Robin boundary conditions gives
\[
 a_k''-a_k'-\Lambda_k a_k=0.
\]
For $\Lambda_k<0$, both characteristic roots have positive
real part, so boundedness as $s\rightarrow\infty$ gives
$a_k=0$.
For $\Lambda_k=0$, boundedness makes $a_k$ constant, and
Lemma~\ref{lem:rate-angular-kernel} and the integral conditions
force these constants to vanish.
For $\Lambda_k>0$, boundedness gives
\[
 a_k(s)=a_k(1)e^{-\beta_k(s-1)},
 \qquad
 \beta_k=\frac{\sqrt{1+4\Lambda_k}-1}{2}
 \ge\gamma_+.
\]
\YZrevisioncolour{black}Hence Parseval's identity yields
\YZrevisioncolour{black}\[
 \|v(s,\cdot)\|_{L^2(M)}
 \le e^{-\gamma_+(s-1)}
      \|v(1,\cdot)\|_{L^2(M)}
 \qquad(s\ge1).
\]
\YZrevisioncolour{black}The local Robin estimates \cite[Section~15]{ADN},
combined with Sobolev embedding
\cite[Chapter~9]{Brezis}, give
\YZrevisioncolour{black}\[
 \|v\|_{C^2([s,s+1]\times\overline M)}
 \le C\|v\|_{L^2([s-1,s+2]\times M)}
 \qquad(s\ge2).
\]
\YZrevisioncolour{black}Together with the preceding decay estimate, this proves
\eqref{eq:rate-linear-tail}.
On the entire cylinder, each remaining exponential is
unbounded as $s\rightarrow-\infty$ unless its coefficient
vanishes. Completeness of the eigenbasis proves the
last assertion.
\end{proof}

\begin{lemma}\label{lem:cylinder-subcritical-decay}
For the function $w$ of Lemma~\ref{lem:rate-cylinder-identities},
each $0<\gamma<\gamma_+$ and each integer $k\ge0$,
\[
 \|w\|_{C^k([s,s+1]\times\overline M)}
 \le C_{k,\gamma}e^{-\gamma s}
 \qquad\text{for all sufficiently large }s.
\]
\end{lemma}
\begin{proof}
\YZrevisioncolour{black}Set
\YZrevisioncolour{black}\[
 A(s)=\sup_{\tau\ge s}
 \|w\|_{C^2([\tau,\tau+1]\times\overline M)}.
\]
\YZrevisioncolour{black}Then $A$ is nonincreasing and $A(s)\rightarrow0$.
If $A$ vanishes for some $s$, the conclusion is immediate.
We may therefore assume that $A(s)>0$.

\YZrevisioncolour{black}Fix $0<\gamma<\gamma_+$ and choose $L\ge3$ such that
\YZrevisioncolour{black}\[
 C e^{-\gamma_+(L-2)}
 <\frac12e^{-\gamma L},
 \qquad
 \vartheta=e^{-\gamma L},
\]
\YZrevisioncolour{black}where $C$ is the constant in
\eqref{eq:rate-linear-tail}.
We claim that
\YZrevisioncolour{black}\begin{equation}\label{eq:rate-tail-contraction}
 A(s+L)\le\vartheta A(s)
 \qquad\text{for all sufficiently large }s.
\end{equation}
\YZrevisioncolour{black}Otherwise, there are $s_j\rightarrow\infty$ for which this
inequality fails. Put
\YZrevisioncolour{black}\[
 A_j=A(s_j),\qquad
 v_j(t,\omega)=\frac{w(s_j+t,\omega)}{A_j}
 \quad(t\ge0).
\]
\YZrevisioncolour{black}The $C^2$ norms of $v_j$ on all unit cylinders are at most
one, and
\YZrevisioncolour{black}\[
 (v_j)_{tt}-(v_j)_t+\Delta_Mv_j=0,
 \qquad
 \partial_\nu v_j=\frac{e^{A_jv_j}-1}{A_j}.
\]
\YZrevisioncolour{black}For each fixed $0<\alpha<1$, the boundary data are uniformly
bounded in $C^{1,\alpha}$ on compact cylinders.
The local boundary Schauder estimates
\cite[Theorem~7.3]{ADN} therefore give uniform
$C^{2,\alpha}$ bounds on smaller cylinders.
After passing to a subsequence, $v_j$ converges locally
in $C^2$ on $(0,\infty)\times\overline M$ to a solution
of the linear Robin equation.
Dividing \eqref{eq:rate-stationary-identity} by $A_j$
and using \eqref{eq:rate-quadratic-remainder}, we have
\YZrevisioncolour{black}\[
 \frac{|\mathcal R_i(s_j+t)|}{A_j}
 \le C A_j\rightarrow0.
\]
\YZrevisioncolour{black}Thus the limit also satisfies the integral conditions in
Lemma~\ref{lem:rate-linear-cylinder}.
The failure of \eqref{eq:rate-tail-contraction} gives
$t_j\ge L$ such that
\YZrevisioncolour{black}\[
 \|v_j\|_{C^2([t_j,t_j+1]\times\overline M)}
 >\vartheta.
\]
\YZrevisioncolour{black}If $(t_j)$ is bounded, take a subsequence with
$t_j\rightarrow t_\infty\ge L$.
The limiting solution has $C^2$ norm at least $\vartheta$
on $[t_\infty,t_\infty+1]\times\overline M$,
contrary to \eqref{eq:rate-linear-tail} and the choice of $L$.
If $t_j\rightarrow\infty$, apply the same compactness
argument to $v_j(t_j+\cdot,\cdot)$.
The limit is defined on the entire cylinder, satisfies the
same linear equation and integral conditions, and has
$C^2$ norm at least $\vartheta$ on
$[0,1]\times\overline M$.
This contradicts the last assertion of
Lemma~\ref{lem:rate-linear-cylinder}.
The claim follows.

\YZrevisioncolour{black}Iteration of \eqref{eq:rate-tail-contraction} and
monotonicity of $A$ now give
\YZrevisioncolour{black}\begin{equation}\label{eq:rate-cylinder-C2}
 A(s)\le C_\gamma e^{-\gamma s}
 \qquad\text{for all sufficiently large }s.
\end{equation}
\YZrevisioncolour{black}To estimate higher derivatives, write
\YZrevisioncolour{black}\[
 \partial_\nu w=bw,
 \qquad
 b(s,\theta)=\int_0^1 e^{t w(s,\theta)}\,dt.
\]
\YZrevisioncolour{black}By Lemma~\ref{lem:rate-cylinder-identities}, all derivatives
of $b$ are uniformly bounded for large $s$.
The local Robin estimates \cite[Section~15]{ADN} and
Sobolev embedding therefore yield, for every integer $k\ge0$,
\YZrevisioncolour{black}\[
 \|w\|_{C^k([s,s+1]\times\overline M)}
 \le C_k\|w\|_{L^2([s-1,s+2]\times M)}
 \le C_{k,\gamma}e^{-\gamma s}.
\]
\end{proof}

\YZrevisioncolour{black}We now identify the first two positive eigenspaces.
\YZrevisioncolour{black}\begin{lemma}
\label{lem:att-first-mode}
\YZrevisioncolour{black}The first positive eigenvalue of the Robin operator
\eqref{eq:rate-Robin-operator} satisfies
\YZrevisioncolour{black}\[
 2<\lambda_+<6.
\]
\YZrevisioncolour{black}Its eigenspace is two-dimensional and consists of
\YZrevisioncolour{black}\[
 f_+(\cos\vartheta)
 \bigl(A\cos(2\theta)+B\sin(2\theta)\bigr),
 \qquad A,B\in\mathbb R,
\]
\YZrevisioncolour{black}where $\vartheta$ and $\theta$ are the polar and azimuthal
angles, respectively, and $f_+(x)>0$ for $0\le x<1$.
In particular, $1<\gamma_+<2$.
\end{lemma}

\YZrevisioncolour{black}\begin{proof}
\YZrevisioncolour{black}Put $x=\cos\vartheta$.
In azimuthal frequency $m\ge0$, the eigenvalue problem becomes
\YZrevisioncolour{black}\[
 ((1-x^2)f')'
 +\left(\lambda-\frac{m^2}{1-x^2}\right)f=0,
 \qquad
 -f'(0)=f(0),
\]
with regularity at $x=1$.
Denote the Robin and Dirichlet eigenvalues of this radial
problem by $\mu_{m,n}$ and $d_{m,n}$, respectively.
Odd reflection across the equator selects degrees
$l=m+1,m+3,\dots$ in the spherical harmonic expansion
\cite[Section~10.3, Theorems~10.6--10.7]{Teschl}. Thus
\YZrevisioncolour{black}\[
 d_{m,n}=(m+2n-1)(m+2n),
 \qquad n\ge1.
\]
\YZrevisioncolour{black}The Dirichlet form domain has codimension one in the
Robin form domain. Hence the min--max principle
\cite[Theorem~4.10]{Teschl} gives
\YZrevisioncolour{black}\[
 \mu_{m,n}<d_{m,n}<\mu_{m,n+1}.
\]
\YZrevisioncolour{black}The inequalities are strict because the regular solution
at $x=1$ is unique up to multiplication, whereas a common
Robin and Dirichlet eigenvalue would require
$f(0)=f'(0)=0$.
Away from the Dirichlet spectrum, normalize the regular
solution by $f(0;\lambda)=1$ and set
\YZrevisioncolour{black}\[
 R_m(\lambda)=-f'(0;\lambda).
\]
\YZrevisioncolour{black}Differentiating the equation in $\lambda$ and using
Green's identity yields
\YZrevisioncolour{black}\[
 R_m'(\lambda)
 =-\int_0^1 f(x;\lambda)^2\,dx<0.
\]
\YZrevisioncolour{black}The Robin eigenvalues are therefore the solutions of
$R_m(\lambda)=1$.

\YZrevisioncolour{black}For $m=2$, the normalized regular solutions at
$\lambda=2$ and $\lambda=6$ are, respectively,
\YZrevisioncolour{black}\[
 \frac{(1-x)(2+x)}{2(1+x)}
 \qquad\text{and}\qquad
 1-x^2.
\]
\YZrevisioncolour{black}Thus
\YZrevisioncolour{black}\[
 R_2(2)=\frac32,\qquad R_2(6)=0.
\]
\YZrevisioncolour{black}Since $d_{2,1}=12$, monotonicity and interlacing show that
\YZrevisioncolour{black}\[
 \mu_{2,1}=\lambda_*\in(2,6).
\]

\YZrevisioncolour{black}For $m=0$, the constant trial function gives
$\mu_{0,1}<0$, while interlacing gives $\mu_{0,2}>2$.
Let $y$ be a nonzero regular solution at
$\lambda=\lambda_*$ in this frequency.
Then $(1-x^2)y''$ is a nonzero regular solution in
frequency two and therefore satisfies the Robin condition.
The equation for $y$ gives
\YZrevisioncolour{black}\[
 y''(0)=-\lambda_*y(0),
 \qquad
 y'''(0)=(2-\lambda_*)y'(0).
\]
\YZrevisioncolour{black}Consequently,
\YZrevisioncolour{black}\[
 R_0(\lambda_*)
 =-\frac{y'(0)}{y(0)}
 =\frac{\lambda_*}{\lambda_*-2}>1.
\]
\YZrevisioncolour{black}The first two radial Dirichlet eigenvalues are $2$ and $12$,
so $R_0$ is strictly decreasing on $(2,6)$.
Since $R_0(6)=0$, it follows that
\YZrevisioncolour{black}\[
 \lambda_*<\mu_{0,2}<6.
\]
\YZrevisioncolour{black}In particular, the radial problem has exactly one
negative eigenvalue, and its first positive eigenvalue
is larger than $\lambda_*$.
In frequency one,
Lemma~\ref{lem:rate-angular-kernel} provides a zero
eigenvalue. Since $d_{1,1}=6$, interlacing gives
\YZrevisioncolour{black}\[
 \mu_{1,1}=0,\qquad \mu_{1,2}>6.
\]
\YZrevisioncolour{black}For $m\ge3$, the radial form domains coincide with that
for $m=2$, and the corresponding Rayleigh quotients differ by
\YZrevisioncolour{black}\[
 (m^2-4)
 \frac{\displaystyle\int_0^1
              \frac{|f(x)|^2}{1-x^2}\,dx}
      {\displaystyle\int_0^1|f(x)|^2\,dx}
 \ge m^2-4.
\]
\YZrevisioncolour{black}Hence
\YZrevisioncolour{black}\[
 \mu_{m,1}\ge\lambda_*+m^2-4>\lambda_*.
\]
\YZrevisioncolour{black}Therefore $\lambda_+=\lambda_*$, and only frequency two
contributes to $E_+$.
A first radial eigenfunction can be chosen nonnegative
by the variational characterization. The differential
equation and Robin condition then imply that it is
positive on $[0,1)$.
Its uniqueness up to multiplication gives the stated
two-dimensional eigenspace. The bounds for $\gamma_+$
follow from \eqref{eq:rate-exponent}.
\end{proof}

\YZrevisioncolour{black}\begin{lemma}
\label{lem:second-radial-mode}
\YZrevisioncolour{black}The second distinct positive eigenvalue $\lambda_{++}$
is simple, and its eigenfunctions are independent of
the azimuthal angle. Moreover,
\YZrevisioncolour{black}\[
 2<\lambda_+<\lambda_{++}<6<\lambda_3.
\]
\YZrevisioncolour{black}Its eigenfunction $\chi$ can be normalized by
$\chi|_{\partial M}=1$. With this normalization,
\YZrevisioncolour{black}\[
 \int_M\chi\,d\sigma
 =-\frac{2\pi}{\kappa(\kappa+1)}.
\]
\YZrevisioncolour{black}In particular,
\YZrevisioncolour{black}\[
 \gamma_+<\kappa<2<\min\{2\gamma_+,\gamma_3\}.
\]
\end{lemma}
\begin{proof}
By the interlacing inequalities and frequency comparisons
in the proof of Lemma~\ref{lem:att-first-mode},
$\lambda_{++}=\mu_{0,2}\in(\lambda_+,6)$ is simple,
and every positive eigenvalue other than $\lambda_+$
and $\lambda_{++}$ exceeds $6$.
If the boundary value of $\chi$ vanished, the Robin condition
would give zero normal derivative there, and uniqueness for the
ordinary differential equation would force $\chi=0$.
Hence the stated normalization is possible.
Integrating the eigenvalue equation gives
\YZrevisioncolour{black}\[
 \lambda_{++}\int_M\chi\,d\sigma
 =-\int_{\partial M}\partial_\nu\chi\,d\theta
 =-2\pi.
\]
\YZrevisioncolour{black}Since $\lambda_{++}=\kappa(\kappa+1)$, this proves the
integral identity. The exponent inequalities follow
from the corresponding eigenvalue bounds.
\end{proof}

We are ready to prove Theorem~\ref{cor:second-mode-density-asymptotics}.
\begin{proof}[Proof of Theorem~\ref{cor:second-mode-density-asymptotics}]
Translate $a$ to zero and fix
$\kappa<\eta<\min\{2\gamma_+,\gamma_3\}$.
Choose $\eta/2<\gamma<\gamma_+$ and set $\delta=2\gamma$.
For the function $w$ in Lemma~\ref{lem:rate-cylinder-identities}, write
\[
 g=e^w-1-w
 \quad\text{on }(s_0,\infty)\times\partial M.
\]
Lemma~\ref{lem:cylinder-subcritical-decay} gives, for every
integer $m\ge0$,
\[
 \|g\|_{C^m([s,s+1]\times\partial M)}
 \le C_m e^{-\delta s}.
\]

Let $(y,\theta)$ be inward normal coordinates near
$\partial M$, so that $\partial_\nu=-\partial_y$ at
$y=0$.
Choose a smooth cutoff $\zeta(y)$ supported in this
neighbourhood and equal to one near $y=0$, and define
\[
 \ell(s,y,\theta)=-y\zeta(y)g(s,\theta),
\]
extended by zero elsewhere.
Then $\ell=0$ and $\partial_\nu\ell=g$ on $\partial M$,
and all derivatives of $\ell$ are $O(e^{-\delta s})$.
Thus $v=w-\ell$ satisfies
\begin{equation}\label{eq:endpoint-lifted-equation}
 v_{ss}-v_s-Lv=f,
 \qquad
 \partial_\nu v=v,
 \qquad
 f=-(\partial_s^2-\partial_s+\Delta_M)\ell,
\end{equation}
\YZrevisioncolour{black}where
\YZrevisioncolour{black}\begin{equation}\label{eq:endpoint-forcing}
 \|f(s)\|_{L^2(M)}\le Ce^{-\delta s}.
\end{equation}
\YZrevisioncolour{black}Moreover, $v(s)\rightarrow0$ in $L^2(M)$.
Use the orthonormal eigenbasis $(\psi_k)$ from
Lemma~\ref{lem:rate-linear-cylinder}, and set
\YZrevisioncolour{black}\[
 a_k(s)=\langle v(s),\psi_k\rangle_{L^2(M)},
 \qquad
 f_k(s)=\langle f(s),\psi_k\rangle_{L^2(M)}.
\]
\YZrevisioncolour{black}Integration by parts gives
\[
 a_k''-a_k'-\Lambda_k a_k=f_k.
\]
There are only finitely many $\Lambda_k\le0$.
For these eigenvalues, the characteristic roots have
nonnegative real parts, and the homogeneous equation
has no nonzero solution tending to zero at infinity.
Variation of constants, with $a_k(s)\rightarrow0$, gives
\YZrevisioncolour{black}\[
 |a_k(s)|
 \le C_k\int_s^\infty(1+t-s)|f_k(t)|\,dt
 \le C_k e^{-\delta s}.
\]
\YZrevisioncolour{black}Hence the contribution of these modes is
$O(e^{-\delta s})$ in $L^2(M)$.

For $\Lambda_k>0$, put
\[
 \beta_k=\frac{\sqrt{1+4\Lambda_k}-1}{2}.
\]
\YZrevisioncolour{black}Fix a sufficiently large $S$.
Solving the coefficient equation and excluding its
growing exponential gives
\YZrevisioncolour{black}\begin{equation}\label{eq:endpoint-modal-formula}
 \begin{split}
 a_k(s)={}&B_ke^{-\beta_k(s-S)}\\
 &-\frac{1}{1+2\beta_k}
 \left[
 \int_S^s e^{-\beta_k(s-t)}f_k(t)\,dt
 +\int_s^\infty e^{-(1+\beta_k)(t-s)}f_k(t)\,dt
 \right].
 \end{split}
\end{equation}
\YZrevisioncolour{black}Evaluating at $s=S$ and applying Minkowski's inequality
and Parseval's identity, we obtain
\[
 \|(B_k)_{\Lambda_k>0}\|_{\ell^2}
 \le \|v(S)\|_{L^2(M)}
 +\int_S^\infty
 e^{-(1+\gamma_+)(t-S)}
 \|f(t)\|_{L^2(M)}\,dt
 <\infty.
\]

For $\Lambda_k\in\{\lambda_+,\lambda_{++}\}$ we have
$\beta_k\le\kappa<\delta$. Thus $\int_S^\infty e^{\beta_k t}f_k(t)\,dt$
converges. In \eqref{eq:endpoint-modal-formula}, absorbing this integral
into the coefficient of $e^{-\beta_k s}$ leaves a remainder
$O(e^{-\delta s})$. As $\ker(L-\lambda_{++})=\operatorname{span}\{\chi\}$,
the projections onto these two eigenspaces have the form
\[
 e^{-\gamma_+s}\psi_a+O_{L^2(M)}(e^{-\delta s}),\qquad
 c_a e^{-\kappa s}\chi+O_{L^2(M)}(e^{-\delta s}).
\]
For $\Lambda_k>\lambda_{++}$, we have $\beta_k\ge\gamma_3$.
Minkowski's inequality and \eqref{eq:endpoint-forcing} give
\[
 \begin{aligned}
 \left(\sum_{\Lambda_k>\lambda_{++}}|a_k(s)|^2\right)^{1/2}
 \le{}& C e^{-\gamma_3(s-S)}
   +C\int_S^s e^{-\gamma_3(s-t)}e^{-\delta t}\,dt\\
   &+C\int_s^\infty e^{-(1+\gamma_3)(t-s)}e^{-\delta t}\,dt
   \le C_\eta e^{-\eta s},
 \end{aligned}
\]
since $\eta<\min\{\delta,\gamma_3\}$. Adding the lift $\ell$ and
the nonpositive modes gives the same $L^2(M)$ bound for
\[
 q=w-e^{-\gamma_+s}\psi_a-c_a e^{-\kappa s}\chi .
\]
Writing $\Pi_+$ for the orthogonal projection onto $E_+$, we obtain
\[
 \psi_a=\lim_{s\rightarrow\infty} e^{\gamma_+s}\Pi_+w(s),
 \qquad
 c_a=\lim_{s\rightarrow\infty}e^{\kappa s}
       \frac{\langle w(s),\chi\rangle_{L^2(M)}}{\|\chi\|_{L^2(M)}^2}.
\]
These limits identify both coefficients independently of $\eta$.
Since $q_{ss}-q_s+\Delta_M q=0$ and $(\partial_\nu-1)q=g$,
the local Robin estimates \cite[Section~15]{ADN} and Sobolev
embedding \cite[Chapter~9]{Brezis} give, for every $k\ge0$,
\[
 \|q\|_{C^k([s,s+1]\times\overline M)}
 \le C_k\bigl(\|q\|_{L^2([s-1,s+2]\times M)}
    +\|g\|_{C^{k+1}([s-1,s+2]\times\partial M)}\bigr)
 \le C_{k,\eta}e^{-\eta s}.
\]
Returning to spatial coordinates proves \eqref{eq:second-angular-expansion}
and its derivative estimates, since each spatial derivative contributes
at most a factor $r^{-1}$. On each fixed $B_R^+$ these estimates give
\[
 |U_{a,r}(X)-U_0(X)|\le C_R r^{\gamma_+}|X|^{\gamma_+},
 \qquad
 |\nabla(U_{a,r}-U_0)(X)|\le C_R r^{\gamma_+}|X|^{\gamma_+-1}.
\]
On $D_R$ they give
$|e^{u_{a,r}(x)}-|x|^{-1}|\le C_Rr^{\gamma_+}|x|^{\gamma_+-1}$.
Integration yields the claimed strong norm estimates.

\YZrevisioncolour{black}On $\partial M$, the function $\psi_a$ has zero mean
by Lemma~\ref{lem:att-first-mode}, while $\chi=1$.
Expanding the exponential and using $\eta<2\gamma_+$
gives
\YZrevisioncolour{black}\[
 \int_{\mathbb S^1}
 \rho e^{u(a+\rho\theta)}\,d\theta
 =2\pi+2\pi c_a\rho^\kappa+O(\rho^\eta).
\]
\YZrevisioncolour{black}Integration in $\rho$ and division by $r$ prove
\eqref{eq:sharp-boundary-density}.
The term linear in $\psi_a$ also integrates to zero
in the Dirichlet energy, since $U_0$ is independent
of the azimuthal angle.
For the term involving $\chi$, integration by parts,
using $\Delta_M\Phi_0=1$ and
$\partial_\nu\Phi_0=1$, yields
\YZrevisioncolour{black}\[
 \begin{aligned}
 \int_M\bigl(
 -\kappa\chi+\nabla_M\Phi_0\cdot\nabla_M\chi
 \bigr)\,d\sigma
 &=2\pi-(\kappa+1)\int_M\chi\,d\sigma\\
 &=\frac{2\pi(\kappa+1)}{\kappa}.
 \end{aligned}
\]
\YZrevisioncolour{black}Its contribution to $d_U(a,r)$ is therefore
\YZrevisioncolour{black}\[
 \frac{2c_a}{r}
 \int_0^r\rho^\kappa\,d\rho\,
 \frac{2\pi(\kappa+1)}{\kappa}
 =\frac{4\pi c_a}{\kappa}r^\kappa.
\]
The quadratic terms are $O(r^{2\gamma_+})$, and the
cross term with the remainder is $O(r^\eta)$.
This proves
\eqref{eq:sharp-dirichlet-density}.
The realization of the coefficients and optimality of the
rates follow from Theorem~\ref{thm:att-endpoint} below.
\end{proof}

\YZrevisioncolour{black}\begin{lemma}
\label{lem:att-cylinder-inverse}
\YZrevisioncolour{black}Set
\YZrevisioncolour{black}\[
 Z=\mathbb R\times M,\qquad
 B=\partial_\nu-1,\qquad
 P=\partial_s^2-\partial_s+\Delta_M.
\]
\YZrevisioncolour{black}Let $\beta>0$ satisfy
$\beta(\beta+1)\notin\operatorname{spec}L$.
There is a linear operator $K_\beta$ such that, for every
$g$ with $e^{\beta s}g\in H^{5/2}(\partial Z)$,
\YZrevisioncolour{black}\[
 PK_\beta g=0\quad\text{in }Z,
 \qquad
 BK_\beta g=g\quad\text{on }\partial Z,
\]
\YZrevisioncolour{black}and
\YZrevisioncolour{black}\[
 \|e^{\beta s}K_\beta g\|_{H^4(Z)}
 \le C_\beta
 \|e^{\beta s}g\|_{H^{5/2}(\partial Z)}.
\]
\end{lemma}

\YZrevisioncolour{black}\begin{proof}
\YZrevisioncolour{black}Conjugation gives
\YZrevisioncolour{black}\[
 P_\beta=e^{\beta s}Pe^{-\beta s}
 =\partial_s^2-(2\beta+1)\partial_s
   +\Delta_M+\beta(\beta+1),
 \qquad
 B(e^{-\beta s}v)=e^{-\beta s}Bv.
\]
\YZrevisioncolour{black}For functions satisfying the homogeneous Robin condition,
Fourier transformation in $s$ and expansion in the
eigenbasis of $L$ reduce $P_\beta$ to the multipliers
\[
 D_k(\xi)
 =\beta(\beta+1)-\Lambda_k-\xi^2
  -i(2\beta+1)\xi.
\]
A zero of $D_k$ would require $\xi=0$ and
$\beta(\beta+1)=\Lambda_k$, contrary to the hypothesis.
Since the spectrum of $L$ is bounded below and
$\Lambda_k\rightarrow\infty$, we obtain
\[
 |D_k(\xi)|
 \ge c_\beta(1+\xi^2+|\Lambda_k|)
 \qquad(k\ge1,\ \xi\in\mathbb R).
\]
\YZrevisioncolour{black}Division by these multipliers defines an inverse
$Q_\beta$ for the homogeneous Robin problem.
Plancherel's identity and the Robin elliptic estimate
\cite[Section~15]{ADN} give
\YZrevisioncolour{black}\[
 P_\beta Q_\beta F=F,\qquad BQ_\beta F=0,
 \qquad
 \|Q_\beta F\|_{H^2(Z)}
 \le C_\beta\|F\|_{L^2(Z)}.
\]
\YZrevisioncolour{black}For $F\in H^2(Z)$, apply the same local elliptic
estimates on overlapping cylinders of fixed length
and sum over their translates. This yields
\YZrevisioncolour{black}\[
 \begin{aligned}
 \|Q_\beta F\|_{H^4(Z)}
 &\le C_\beta\bigl(
       \|F\|_{H^2(Z)}
       +\|Q_\beta F\|_{L^2(Z)}
       \bigr)\\
 &\le C_\beta\|F\|_{H^2(Z)}.
 \end{aligned}
\]

\YZrevisioncolour{black}Now put $G=e^{\beta s}g$.
The trace extension theorem
\cite[Theorem~1.5.1.2]{Grisvard}, applied in uniform
boundary charts with a partition of unity of bounded
overlap, provides a bounded linear choice of
$\ell\in H^4(Z)$ such that
\YZrevisioncolour{black}\[
 \ell=0,\qquad \partial_\nu\ell=G
 \quad\text{on }\partial Z,
 \qquad
 \|\ell\|_{H^4(Z)}
 \le C\|G\|_{H^{5/2}(\partial Z)}.
\]
\YZrevisioncolour{black}Define
\YZrevisioncolour{black}\[
 K_\beta g
 =e^{-\beta s}
   \bigl(\ell-Q_\beta(P_\beta\ell)\bigr).
\]
\YZrevisioncolour{black}Then $PK_\beta g=0$ and
$BK_\beta g=e^{-\beta s}G=g$.
Moreover,
\YZrevisioncolour{black}\[
 \|e^{\beta s}K_\beta g\|_{H^4(Z)}
 \le C_\beta\|\ell\|_{H^4(Z)}
 \le C_\beta\|G\|_{H^{5/2}(\partial Z)}.
\]
\end{proof}

\YZrevisioncolour{black}\begin{theorem}\label{thm:att-endpoint}
\YZrevisioncolour{black}Let $\lambda>0$ be an eigenvalue of $L$, let
$0\ne\psi\in\ker(L-\lambda)$ be real-valued, and set
\YZrevisioncolour{black}\[
 \alpha=\frac{\sqrt{1+4\lambda}-1}{2}.
\]
\YZrevisioncolour{black}Choose $\beta$ such that
\YZrevisioncolour{black}\[
 \alpha<\beta<2\alpha,
 \qquad
 \beta(\beta+1)\notin\operatorname{spec}L.
\]
\YZrevisioncolour{black}There exist $\tau_0,r_0>0$ such that, for every real $\tau$
with $0<|\tau|<\tau_0$, there is a stationary weak extension
solution $U_\tau\in H^1(B_{r_0}^+)$ satisfying
\YZrevisioncolour{black}\[
 U_\tau(X)
 =U_0(X)+\tau|X|^\alpha
       \psi\left(\frac{X}{|X|}\right)
       +O(|X|^\beta).
\]
\YZrevisioncolour{black}The solution is smooth up to the flat boundary away from zero,
and zero is its only singular point. For every integer $k\ge0$,
the derivatives of order $k$ of the remainder are
$O(|X|^{\beta-k})$.

\YZrevisioncolour{black}The choice $\lambda=\lambda_+$ realizes the exponent
$\gamma_+$ in the trace and strong $H^1$ estimates, while
$\psi=\chi$ gives a nonzero radial coefficient in
\eqref{eq:second-angular-expansion}. Moreover, every sufficiently
small pair $(\Psi,c)\in E_+\times\mathbb R$ occurs as the two
coefficients in \eqref{eq:second-angular-expansion}.
\end{theorem}

\YZrevisioncolour{black}\begin{proof}
\YZrevisioncolour{black}We use the operators $P$, $B$, and $K_\beta$ from
Lemma~\ref{lem:att-cylinder-inverse}.
Choose $\zeta\in C^\infty(\mathbb R)$ with $0\le\zeta\le1$,
$\zeta=0$ on $(-\infty,0]$, and $\zeta=1$ on $[1,\infty)$.
Set
\YZrevisioncolour{black}\[
 b_\tau(s,\omega)=\tau e^{-\alpha s}\psi(\omega),
 \qquad
 X_\beta=\{q:e^{\beta s}q\in H^4(Z)\},
 \qquad
 \|q\|_{X_\beta}=\|e^{\beta s}q\|_{H^4(Z)}.
\]
The eigenvalue equation and $\lambda=\alpha(\alpha+1)$ give
$Pb_\tau=0$ and $Bb_\tau=0$.
Writing $N(z)=e^z-1-z$, consider
\YZrevisioncolour{black}\[
 \mathcal T_\tau(q)
 =K_\beta\left(
       \zeta N(b_\tau+q)\big|_{\partial Z}
          \right).
\]
\YZrevisioncolour{black}The trace theorem and Sobolev multiplication theorem
\cite[Theorems~1.5.1.2 and~1.4.4.2]{Grisvard}, applied
in uniform local coordinates, give
\YZrevisioncolour{black}\[
 \|\Tr(e^{\beta s}q)\|_{H^{7/2}(\partial Z)}
 \le C\|q\|_{X_\beta}
\]
\YZrevisioncolour{black}and the multiplication algebra property of
$H^3(\partial Z)$.
To apply this estimate, choose a smooth function $\eta$ equal
to zero for $s\le-1$ and to one for $s\ge0$.
The boundary traces satisfy
\YZrevisioncolour{black}\[
 \|\eta b_\tau\|_{H^3(\partial Z)}\le C|\tau|,
 \qquad
 \|\eta q\|_{H^3(\partial Z)}\le C\|q\|_{X_\beta}.
\]
\YZrevisioncolour{black}Thus all unweighted factors can be replaced by their products
with $\eta$ on the support of $\zeta$.
Using
\YZrevisioncolour{black}\[
 N(z)=z^2\int_0^1(1-t)e^{tz}\,dt
\]
\YZrevisioncolour{black}and the multiplication estimate, we obtain, whenever
$\|q\|_{X_\beta},\|\widetilde q\|_{X_\beta}\le R$ and
$|\tau|+R$ is sufficiently small,
\YZrevisioncolour{black}\begin{align*}
 \|e^{\beta s}\zeta N(b_\tau+q)\|_{H^{5/2}(\partial Z)}
 &\le C\bigl(\tau^2+|\tau|R+R^2\bigr),\\
 \left\|
 e^{\beta s}\zeta
 \bigl[N(b_\tau+q)-N(b_\tau+\widetilde q)\bigr]
 \right\|_{H^{5/2}(\partial Z)}
 &\le C(|\tau|+R)\|q-\widetilde q\|_{X_\beta}.
\end{align*}
For the quadratic term, distribute the weight among
$b_\tau^2$, $b_\tau q$, and $q^2$.
The inequality $\beta<2\alpha$ bounds the first contribution,
and Sobolev multiplication bounds the others.
The exponential series and the same factorization for the
difference give the displayed bounds.

\YZrevisioncolour{black}Choose $R=C_0\tau^2$, where $C_0$ is sufficiently large.
Lemma~\ref{lem:att-cylinder-inverse} shows that, for
$|\tau|$ sufficiently small, $\mathcal T_\tau$ maps the closed
ball of radius $R$ in $X_\beta$ into itself and has Lipschitz
constant at most $1/2$.
The contraction mapping theorem
\cite[Theorem~5.7]{Brezis} therefore gives a fixed point
$q_\tau$ satisfying
\YZrevisioncolour{black}\[
 Pq_\tau=0,\qquad
 Bq_\tau=\zeta N(b_\tau+q_\tau),\qquad
 \|q_\tau\|_{X_\beta}\le C\tau^2.
\]
\YZrevisioncolour{black}Consequently, $w_\tau=b_\tau+q_\tau$ satisfies
\YZrevisioncolour{black}\[
 (w_\tau)_{ss}-(w_\tau)_s+\Delta_Mw_\tau=0,
 \qquad
 \partial_\nu w_\tau=e^{w_\tau}-1
 \qquad (s>1).
\]
\YZrevisioncolour{black}The weighted $H^4$ estimate and Sobolev embedding first give
\YZrevisioncolour{black}\[
 \|q_\tau\|_{C^{2,\sigma}([s,s+1]\times\overline M)}
 \le C\tau^2e^{-\beta s}
 \qquad (s\ge2,\ 0<\sigma<1/2).
\]
\YZrevisioncolour{black}Applying the local Robin boundary estimates
\cite[Theorem~7.3]{ADN} on nested cylinders and differentiating
the boundary equation then yields
\YZrevisioncolour{black}\[
 \|q_\tau\|_{C^k([s,s+1]\times\overline M)}
 \le C_k\tau^2e^{-\beta s}
 \qquad (s\ge2,\ k\ge0).
\]
\YZrevisioncolour{black}At each step the nonlinear boundary term has size
$O(\tau^2e^{-2\alpha s})$, which decays faster because
$2\alpha>\beta$.

\YZrevisioncolour{black}For $0<r<r_0$, with $r_0$ sufficiently small, define
\YZrevisioncolour{black}\[
 U_\tau(r\omega)
 =-\log r+\Phi_0(\omega)+w_\tau(-\log r,\omega).
\]
\YZrevisioncolour{black}The polar-coordinate identities in
Lemma~\ref{lem:rate-cylinder-identities} give
\YZrevisioncolour{black}\[
 \Delta U_\tau=0,\qquad
 -\partial_tU_\tau=e^{u_\tau}
\]
\YZrevisioncolour{black}away from zero, where $u_\tau$ is the boundary trace.
The preceding estimates also give the asserted expansion
and all its derivative estimates.
In particular,
\YZrevisioncolour{black}\[
 U_\tau\in H^1(B_{r_0}^+),\qquad
 e^{u_\tau}\in L^1(D_{r_0}),\qquad
 \int_{S_r^+}|\partial_rU_\tau|\,d\sigma=O(r).
\]
\YZrevisioncolour{black}Integration by parts on punctured half-balls, followed by
$r\rightarrow0$, proves the weak equation across the origin.
Moreover,
\YZrevisioncolour{black}\[
 u_\tau(x)=-\log|x|+O(|x|^\alpha),
\]
\YZrevisioncolour{black}so zero is singular, whereas every other boundary point
sufficiently close to zero is regular.

\YZrevisioncolour{black}We next verify stationarity across the origin.
Let $Y$ be a smooth compactly supported vector field satisfying
$Y_3=0$ on the flat boundary.
Integration by parts on a punctured half-ball leaves terms
on $S_r^+$ and $\partial D_r$.
Since
\YZrevisioncolour{black}\[
 T(U_\tau)-T(U_0)=O(r^{\alpha-2}),
 \qquad
 e^{u_\tau}-e^{u_0}=O(r^{\alpha-1}),
\]
\YZrevisioncolour{black}the difference between these boundary terms and those for
$U_0$ is bounded by $Cr^\alpha\|Y\|_{C^0}$.
It therefore tends to zero.
The corresponding terms for $U_0$ also tend to zero by its
stationarity, established in
Proposition~\ref{i:prop:stationary-family}.
This proves \eqref{eq:stationarity}, including for vector
fields that do not vanish at the origin.

\YZrevisioncolour{black}For every fixed $R<\infty$, the derivative estimates imply
\YZrevisioncolour{black}\[
 r^{-\alpha}
 \bigl(U_\tau(rX)+\log r-U_0(X)\bigr)
 \rightarrow
 \tau|X|^\alpha\psi\left(\frac{X}{|X|}\right)
 \quad\text{strongly in }H^1(B_R^+).
\]
Indeed, the remainder in this norm is bounded by
$C_R\tau^2r^{\beta-\alpha}$.
The limit is nonzero. Expanding the boundary exponential also gives
\[
 r^{-\alpha}\big(e^{u_{\tau,r}(x)}-|x|^{-1}\big)
 \longrightarrow
 \tau |x|^{\alpha-1}(\Tr\psi)(x/|x|)
 \quad\text{in }L^1(D_R),\qquad u_{\tau,r}(x)=u_\tau(rx)+\log r .
\]
Indeed the scaled error is bounded by
$C_R(r^{\beta-\alpha}|x|^{\beta-1}
+r^\alpha|x|^{2\alpha-1})$. For $\psi\in E_+$,
Lemma~\ref{lem:att-first-mode} gives $\Tr\psi\ne0$. Hence the trace,
$L^1$ and strong $H^1$ rates at exponent $\gamma_+$ are attained.
For $\psi=\chi$, the two coefficients in
\eqref{eq:second-angular-expansion} are $(0,\tau)$.
The formulas \eqref{eq:sharp-boundary-density} and
\eqref{eq:sharp-dirichlet-density} then prove the optimality
of the corresponding density estimates.

To prescribe both coefficients, use Lemma~\ref{lem:second-radial-mode}
to choose
\YZrevisioncolour{black}\[
 \kappa<\beta_*<\min\{2\gamma_+,\gamma_3\}.
\]
\YZrevisioncolour{black}There is no spectral exponent between $\kappa$ and $\gamma_3$,
so $\beta_*(\beta_*+1)\notin\operatorname{spec}L$.
For $(\Psi,c)\in E_+\times\mathbb R$, set
\YZrevisioncolour{black}\[
 b_{\Psi,c}(s,\omega)
 =e^{-\gamma_+s}\Psi(\omega)
   +ce^{-\kappa s}\chi(\omega),
 \qquad
 \epsilon=\|\Psi\|_{L^2(M)}+|c|.
\]
\YZrevisioncolour{black}Both summands satisfy the homogeneous interior equation and
Robin condition.
Since $E_+$ is finite dimensional and $\beta_*<2\gamma_+$,
the preceding nonlinear estimates apply with $|\tau|$
replaced by $\epsilon$.
For $\epsilon$ sufficiently small, the same contraction
argument gives
\YZrevisioncolour{black}\[
 \|q_{\Psi,c}\|_{X_{\beta_*}}\le C\epsilon^2.
\]
\YZrevisioncolour{black}Returning to the half-ball yields
\YZrevisioncolour{black}\[
 U_{\Psi,c}(r\omega)
 =U_0(r\omega)+r^{\gamma_+}\Psi(\omega)
   +cr^\kappa\chi(\omega)+O(r^{\beta_*}),
\]
\YZrevisioncolour{black}with the corresponding estimates for every derivative.
The preceding integration-by-parts argument proves the weak
equation and stationarity across zero.
Since $\beta_*>\kappa$, the two asymptotic coefficients are
exactly the prescribed pair $(\Psi,c)$.
\end{proof}

Next, we prove  Corollary~\ref{thm:angular-entropy-main}.
\begin{proof}[Proof of Corollary~\ref{thm:angular-entropy-main}]
For small $r$, set $w_r(\theta)=u(a+re^{i\theta})-
\langle u(a+re^{i\cdot})\rangle$. On the equator $\chi=1$
and $\psi_a$ has zero mean. Thus \eqref{eq:second-angular-expansion}
gives $w_r=r^{\gamma_+}\Tr\psi_a+O(r^\eta)$ uniformly in $\theta$.
Since $\langle w_r\rangle=0$ and
$h_{a,r}=e^{w_r}/\langle e^{w_r}\rangle$, Taylor expansion gives
\[
 \mathcal H_a(r)
 =\frac{\langle w_r e^{w_r}\rangle}{\langle e^{w_r}\rangle}
       -\log\langle e^{w_r}\rangle
 =\tfrac12\langle w_r^2\rangle+O(\|w_r\|_\infty^3),
\]
which yields \eqref{eq:angular-entropy-asymptotic}. For a radial
trace $w_r=0$, so $\Tr\psi_a=0$. The description of $E_+$ in
Lemma~\ref{lem:att-first-mode} gives $\psi_a=0$.
\end{proof}

\YZrevisioncolour{black}\vspace{3mm}
\noindent \textbf{Acknowledgments:}
Minbo Yang was partially supported by the National Natural Science Foundation of China (No.~12471114) and the Natural Science Foundation of Zhejiang Province (No.~LZ26A010002). Shunneng Zhao was partially supported by the National Natural Science Foundation of China (No.~12401146) and the Natural Science Foundation of Zhejiang Province (No.~LMS25A010007).
The authors used OpenAI models as an auxiliary tool in organization of arguments, and preliminary checking of mathematical derivations. All mathematical statements, proofs, references, and conclusions appearing in the manuscript were verified and written by the authors.

\YZrevisioncolour{black}
\end{document}